\def\TACclean{1}
\documentclass[10pt,journal,twoside]{IEEEtran}
\ifdefined\pdfminorversion
\fi
\ifdefined\TACclean\else
  \def\TACchanges{1}
\fi
\usepackage[T1]{fontenc}
\usepackage[utf8]{inputenc}
\usepackage{amsmath,amssymb,mathtools,mathptmx}
\usepackage{microtype,xcolor,graphicx,booktabs}
\usepackage[hidelinks]{hyperref}
\usepackage[nameinlink,noabbrev]{cleveref}
\definecolor{revisionblue}{RGB}{0,65,155}

\DeclareRobustCommand{\revisioncolor}{}
\DeclareRobustCommand{\rev}[1]{\begingroup\ifdefined\TACchanges\color{revisionblue}\fi#1\endgroup}
\newcommand{\R}{\mathbb R}
\newcommand{\norm}[1]{\left\lVert#1\right\rVert}
\newcommand{\dd}{\mathrm d}
\newcommand{\avg}[1]{\left\langle#1\right\rangle}
\newtheorem{assumption}{Assumption}
\newtheorem{lemma}{Lemma}
\newtheorem{proposition}{Proposition}
\newtheorem{theorem}{Theorem}
\newtheorem{remark}{Remark}
\crefname{assumption}{assumption}{assumptions}
\Crefname{assumption}{Assumption}{Assumptions}
\crefname{lemma}{lemma}{lemmas}
\Crefname{lemma}{Lemma}{Lemmas}
\crefname{proposition}{proposition}{propositions}
\Crefname{proposition}{Proposition}{Propositions}
\crefname{theorem}{theorem}{theorems}
\Crefname{theorem}{Theorem}{Theorems}
\crefname{remark}{remark}{remarks}
\Crefname{remark}{Remark}{Remarks}
\allowdisplaybreaks[2]
\hypersetup{pdftitle={Two-Channel Extremum Seeking for Nonlocal Stabilization With State-Input Objectives},pdfauthor={Martin Guay and Denis Dochain},pdfsubject={Two-channel extremum seeking for nonlinear stabilization with state-input objectives}}

\title{Two-Channel Extremum Seeking for Nonlocal Stabilization With State--Input Objectives}
\author{Martin Guay$^{1}$ and Denis Dochain$^{2}$ 
	\thanks{$^{1}$Martin Guay is with the Department of Chemical Engineering, Queen's University, 19 Division Street, Kingston, ON, Canada, K7L 3N6. {\tt\small guaym@queensu.ca} 
        $^{2}$ Denis Dochain is with ICTEAM, UCLouvain, B\^atiment Euler, avenue Georges Lema\^itre 4-6, 1348 Louvain-la-Neuve, Belgium {\tt\small denis.dochain@uclouvain.be}}
}
\begin{document}
\maketitle
\raggedbottom
\begin{abstract}
This paper develops a proportional-integral extremum-seeking controller for scalar-input nonlinear plants using only measurements of a cost that depends on the state and applied input. The target minimizes the cost over state and input and is also a plant equilibrium. The plant may be unstable under constant input. Two demodulation channels account for the state and input dependence of the cost. We derive an averaged model at nonzero probing amplitude that retains the plant and controller dynamics. A quadratic Lyapunov condition establishes its stability on a specified region. The analysis accounts for an internal filter oscillation that can persist as the probing frequency increases. This allows us to prove that the plant state and input baseline remain close to their averaged trajectories for all future time when the probing frequency is sufficiently high. The baseline is the control signal before the probing signal is added. With the prescribed controller initialization and probing startup, these results establish practical stabilization of the optimal equilibrium from {an admitted} set of initial conditions. The eventual error can be made arbitrarily small by first choosing a sufficiently small probing amplitude and then a sufficiently high frequency. The error bound separates displacement of the averaged equilibrium from the difference between actual and averaged trajectories. {A five-state DC network and a friction oscillator illustrate the results.}
\end{abstract}

\section{Introduction}
\label{sec:introduction}

Extremum-seeking control uses measurements of a cost to adjust a plant
input toward an optimal operating condition {\cite{Scheinker2024}}.
Classical stability results
analyze optimization around a stable {or pre-stabilized}
family of plant equilibria \cite{KrsticWang2000}.
{Proportional-integral designs have also been proposed for nonlinear
extremum seeking \cite{Guay2016,GuayDochain2017}.} When the desired
operating point is unstable under constant input, the feedback must also
stabilize the plant. {Minimum-seeking feedback
\cite{ScheinkerKrstic2013,ScheinkerKrstic2014} and extremum-seeking
output regulation \cite{WangGuayBraatz2024} address stabilization
under different structural assumptions.} Here we consider scalar-input nonlinear plants
whose measured cost depends on both the state and the applied input.

Direct input dependence arises, for example, when a cost penalizes
actuator effort or power utilization. A probing signal then changes the
measured cost in two ways. It changes the input argument immediately, and it changes the
state through the plant dynamics. The feedback must account for both
effects. Mulders, Rotea, and Gallo \cite{MuldersRoteaGallo2026} illustrate
the significance of this distinction. They show that objectives with the same
steady-state optimum can produce different responses to high-frequency
probing.

The desired operating point is assumed to minimize the cost jointly
over state and input and to satisfy the plant equilibrium condition.
This requirement restricts the optimization problem. A point that
minimizes the cost among feasible plant equilibria need not minimize it
over independent variations of state and input. Feedback optimization
often addresses the former problem. The methods in
\cite{HeEtAl2024,PRINGL} rely on a stable plant response for each
constant input. {For stable or pre-stabilized plants, Hauswirth
et al.~\cite{Hauswirth2021} quantify sufficient time-scale separation between
plant and optimization dynamics. Bianchi and D\"orfler
\cite{BianchiDorfler2025} give a sufficient condition that avoids
this separation, while Cothren et al.~\cite{CothrenBulloDallAnese2026}
use contraction theory to obtain tracking bounds for systems with
two timescales.}

Other designs incorporate stabilization and permit
unstable linear plants, using plant models and objective derivatives
\cite{Lawrence2021,Jakob2026}. We consider possibly unstable nonlinear
plants under the stated restriction on the target, with cost measurements
as the only online feedback information.

The controller combines proportional-integral action with two demodulation
channels driven by the same cost measurement. Their roles become explicit
in the averaged equations. The first involves the cost derivative along
the direction in which the input acts on the plant. The second involves
the partial derivative with respect to input, with the state held fixed.
{The derivative along the input vector field is generally distinct
from the derivative of the cost along a family of plant equilibria.
This distinction is relevant to the proof of Theorem~1 in
\cite{GuayDochain2017}, as discussed in the subsequent comment
\cite{KrilasevicGrammatico2022} and reply
\cite{GuayDochainReply2022}.}

{Related dual-mode designs use boundary-output costs for diffusion
PDEs \cite{GuayDochainDiffusion2026} and costs depending only on the
state for stochastic systems \cite{GuayWangCaoDamjanovic2026}, whereas
the present controller separates the state-direction and direct input
sensitivities of a joint state--input cost.}

Averaging provides a model for studying the effect of rapid probing on
the coupled plant and controller. {Lie-bracket approximation connects
the stability of an averaged vector field to practical stability of
oscillatory extremum-seeking systems \cite{DurrEtAl2013}.}
At nonzero probing amplitude, the two
averaged channels involve derivatives of a smoothed cost. The analysis
builds on finite-amplitude averaging and oscillatory changes of coordinates
\cite{SuttnerDashkovskiy2022,SuttnerKrstic2023}. The smoothing kernel
used here also appears in \cite{SuttnerEbenbauerDashkovskiy2026}.
{We derive} the averaged equations without truncating
the cost in the probing amplitude. Both channels involve the same
smoothed cost, and the plant and filter states remain in the model.

The main contribution of this paper is a nonlocal practical stabilization
result for the proposed two-channel proportional-integral controller.
We give sufficient conditions on a prescribed operating region under
which the controller practically stabilizes a joint minimum of the
measured cost that is also a plant equilibrium. The plant may be unstable
under constant input, and the cost may depend nonlinearly and
nonseparably on state and input.
The controller requires only cost measurements during operation, while
verification of the stability conditions uses bounds on the plant and
cost.

The role of the measured cost distinguishes the present result from
minimum-seeking stabilization based on strong control Lyapunov functions.
Abdelgalil and Poveda \cite{AbdelgalilPoveda2026} establish semiglobal
practical stabilization using scalar evaluations of strong control
Lyapunov functions.
Their hybrid framework also addresses unknown control directions and
global practical stabilization on smooth compact manifolds. Here, the
measured state--input cost specifies the optimization objective and is
not required to be a control Lyapunov function for the plant augmented
with the input as a state. We establish practical stabilization through
sufficient conditions on the averaged plant and controller dynamics.

The result also quantifies the attainable regulation accuracy.
It provides an error bound for the plant state and input baseline,
where the baseline is the control signal before the probing signal is
added. The bound holds for all future time and separates the transient
response from two effects of persistent probing{: the displacement of the
averaged equilibrium and the difference between actual and averaged
trajectories.} These estimates establish that any prescribed practical
accuracy can be achieved by choosing the probing amplitude sufficiently
small and then choosing the frequency sufficiently high for that
amplitude. The guarantee holds for the admitted set of initial
conditions with the prescribed controller initialization and probing
startup.

{The five-state DC network illustrates stabilization of a prescribed
operating point that is unstable under constant input.
Its nonseparable state--input cost uses the prescribed state and input
references, while the online controller receives only the resulting
scalar cost. The friction oscillator illustrates the role of the input
channel in target selection.}
In the \rev{latter} example, the state
sensitivity vanishes at every plant equilibrium, making the input
channel necessary for selecting the optimum. For the selected gains,
removing the state channel also destabilizes the averaged target.

The remainder of the paper is organized as follows.
\Cref{sec:problem,sec:preliminaries} formulate the stabilization problem,
describe the available measurements, and state the assumptions used in
the analysis. \Cref{sec:controller} presents the proposed two-channel
controller and the resulting nominal closed-loop system.
The averaged equations are derived in \cref{sec:averaged}, and
\cref{sec:averaged-stability} establishes sufficient conditions for
their stability and convergence on a prescribed region.
{\Cref{sec:closeness} bounds the difference between the averaged and
nominal responses for all future time at sufficiently high probing
frequency.} These estimates are combined with the averaged
stability result in \cref{sec:practical-stability} to establish nonlocal
practical stabilization of the optimal steady state.
{\Cref{sec:examples} presents the DC-network and friction
examples and compares the nominal and averaged responses.
\Cref{sec:conclusion} summarizes the main findings.}

\section{Problem formulation}
\label{sec:problem}
\subsection{Plant and available information}
Consider the scalar-input nonlinear system
\begin{equation}\label{eq:plant}
\begin{aligned}
 \dot x=&\,f(x)+g(x)u \\
 J=&\,\phi(x,u)
 \end{aligned}
\end{equation}
where $x\in\mathcal X\subset\R^n$, $u\in\R$, and
$\mathcal X$ is open. The objective $\phi$ is defined on an open
operating domain $\mathcal D\subset\mathcal X\times\R$.
The plant may be unstable under constant inputs.

{The online controller receives the instantaneous scalar cost $J$
and uses its commanded input, probing signal, and internal states.
Plant maps, objective derivatives, state measurements, and the
optimizing pair are not separate inputs to the feedback law.
Constructing or evaluating the cost may require state measurements or
prescribed reference values.
Verification of the stability conditions also uses information about
the plant and cost.}

\subsection{Optimal steady state conditions}
The feasible steady-state set is
\[
 \mathcal E=\{(x,u)\in\mathcal D:f(x)+g(x)u=0\}.
\]
We consider an optimum that is compatible with both the plant dynamics
and joint minimization of the measured objective.

\begin{assumption}
\label{ass:target}
There is an interior pair $(x^\ast,u^\ast)\in\mathcal D$ such that
\begin{equation}
\begin{aligned}
 f(x^\ast)+g(x^\ast)u^\ast&=0,\\
 D_x\phi(x^\ast,u^\ast)&=0,\qquad
 \phi_u(x^\ast,u^\ast)=0.
\end{aligned}
\label{eq:target}
\end{equation}
It is the unique minimizer of $\phi$ on $\mathcal D$, and
$\nabla^2_{(x,u)}\phi(x^\ast,u^\ast)\succ0$.
\end{assumption}
Writing $\phi^\ast=\phi(x^\ast,u^\ast)$, the assumption makes the
target the unique optimal steady state in $\mathcal E$. The Hessian
condition supplies local quadratic growth, without global convexity.
The objective assumptions do not imply closed-loop stability.

\subsection{Practical stabilization objective}
Let $\beta$ denote the controller's input baseline and define
\[
 e(t)=\bigl(x(t)-x^\ast,\,\beta(t)-u^\ast\bigr).
\]
The initialization in Section~\ref{sec:controller} determines the
controller states from $(x_0,\beta_0)$ and the input dither phase. Let
$\mathcal K\Subset\mathcal D$ be a compact set of such pairs admitted
by {the stability and startup conditions below}.
For a fixed {controller design satisfying these conditions} and every accuracy $\delta>0$,
choose $A_0>0$ so that, for each fixed $A\in(0,A_0]$, there is
$\omega_0(A,\mathcal K,\delta)$ for which
\begin{equation}
 \norm{e(t)}\le b_{\mathcal K}(\norm{e(0)},t)+\delta,
 \qquad t\ge0,
 \label{eq:objective}
\end{equation}
whenever $\omega\ge\omega_0$, uniformly for all
$(x_0,\beta_0)\in\mathcal K$ and $\theta_0\in[0,2\pi)$.
The class-$\mathcal{KL}$ function $b_{\mathcal K}$ is uniform over the
selected amplitude range and independent of frequency and initial phase.
Solutions must also be complete, remain in the operating domain,
and have bounded controller states.

{A nonlocal result establishes \eqref{eq:objective} on a prescribed
region satisfying the stated conditions. A semiglobal result requires
a suitable controller design for every prescribed compact initial set.}
Gains and startup duration are fixed
before amplitude and frequency. They are not universal over
unrestricted unknown plants and objectives.

The applied input retains its probing signal, so performance is stated
for $(x,\beta)$. Finite amplitude can displace the averaged equilibrium.
This displacement is distinct from finite-frequency approximation error
and from the difference between $\phi(x,\beta)$ and the measured cost.

\section{Preliminaries and standing assumptions}
\label{sec:preliminaries}
The notation $\norm{\cdot}$ denotes the Euclidean norm and its induced
matrix norm. We write $K\Subset\mathcal D$ when $K$ is compact and lies
in the interior of $\mathcal D$. The derivatives $D_x\phi$ and $\phi_u$
refer to the state and input arguments, respectively. A continuous
function $b$ is of class $\mathcal{KL}$ if $b(\cdot,t)$ is strictly
increasing from zero for each $t$, while $b(r,\cdot)$ is nonincreasing and tends to zero
for each fixed $r>0$. This is the convention used in \eqref{eq:objective}.

\begin{assumption}
\label{ass:regularity}
The fields $f,g$ are $C^4$ on $\mathcal X$, and $\phi$ is $C^5$ on
$\mathcal D$. Every compact state--baseline region $\mathcal C$ used in
the analysis has an amplitude margin $A_{\max}>0$ such that
\begin{equation}
 \mathcal C^{A_{\max}}
 :=\{(x,\beta+s):(x,\beta)\in\mathcal C,\ |s|\le A_{\max}\}
 \Subset\mathcal D.
 \label{eq:expanded-domain}
\end{equation}
All derivative estimates are taken on compact neighborhoods of this
expanded set contained in $\mathcal D$.
\end{assumption}

\begin{remark}
\label{rem:regularity-role}
Assumption~\ref{ass:regularity} provides the regularity and domain margin
needed for the averaging analysis. For $(x,\beta)\in\mathcal C$, every
dither satisfying $|u-\beta|\le A_{\max}$ gives
$(x,u)\in\mathcal C^{A_{\max}}\Subset\mathcal D$, so the measured cost
is defined throughout each dither cycle. The strict inclusion also
leaves room for the small state displacements introduced by the local
flow of $g$. On compact neighborhoods of the expanded set, the stated
differentiability orders provide sufficient regularity for
differentiating the averaging integrals and obtaining uniform Taylor
remainder bounds. These estimates support the coordinate
transformations and the comparison of nominal and averaged dynamics.
The resulting averaging bounds are obtained for each fixed $A>0$,
with constants allowed to depend on $A$.

The assumption does not by itself guarantee that trajectories remain
in the selected region. Admissibility for all time is established
later under the sufficient stability conditions. The derivative bounds
are used in the analysis and verification of these conditions and are
not required by the online feedback law.
\end{remark}


For a $2\pi$-periodic function $v$, its frozen phase mean is
\[
 \avg{v}=\frac1{2\pi}\int_0^{2\pi}v(\theta)\,\dd\theta.
\]
Every other argument, including explicit time dependence, is held fixed
in this operation. 

We define the sensitivities of the unsmoothed cost by
\begin{equation}\label{eq:sensitivities}
\begin{aligned}
 \ell(x,u)&=D_x\phi(x,u)g(x),\\
 \sigma(x,u)&=\tfrac12\partial_u\phi(x,u).
\end{aligned}
\end{equation}
Both vanish at \eqref{eq:target}. The first measures state variation
along $g(x)$ with the input argument fixed. The second is one half of
the partial derivative with respect to the input argument, with $x$
held fixed. The factor $1/2$ matches the normalization of the input
demodulation channel. Neither sensitivity is supplied to the online
controller. Their smoothed counterparts $\ell_a$ and $\sigma_a$, defined
in Section~\ref{sec:averaged}, describe the two demodulation channels
in the averaged dynamics.
\section{Proposed two-channel controller}
\label{sec:controller}
\subsection{Dither signal and demodulation}
We choose constants $k_P,k_I,k_E,\lambda,\lambda_w,t_r>0$. The parameters
$\lambda$, $\lambda_w$, and $t_r$ are the common sensitivity-filter rate,
washout rate, and startup duration, respectively.
For amplitude $A>0$ and frequency $\omega>0$, we prescribe
\begin{equation}\label{eq:phase}
\begin{aligned} 
 \theta(t)=&\,\omega t+\theta_0 \\
 \rho(t)=&\,1-e^{-(t/t_r)^2}
 \end{aligned} 
\end{equation}
for $\theta_0\in[0,2\pi)$. The envelope $\rho(t)$ increases the probing amplitude
$a(t)=A\rho(t)$ smoothly from zero to its limiting value $A$.
The parameter $t_r$ sets the time scale of this increase.
The envelope satisfies $\rho(0)=\dot\rho(0)=0$, has bounded
derivatives, and obeys
$\int_0^\infty(1-\rho(t)^2)\,\dd t<\infty$.
In each averaging argument, $A>0$ is fixed before
$\omega$ is increased.


Let $q=(q_1,q_2,q_3)^\top$ and $p=(p_1,p_2,p_3)^\top$ be the
state-direction and input-channel filter states. With an integral state
$\nu$, we define
\begin{equation}\label{eq:input}
\begin{aligned}
 \beta=&\,\nu-k_Pq_3 \\
 u=&\,\beta-A\rho\sin\theta.
 \end{aligned}
\end{equation}
For $A\le A_{\max}$, the set \eqref{eq:expanded-domain} ensures that
\eqref{eq:input} is admissible whenever $(x,\beta)\in\mathcal C$.
The demodulation signals are
\begin{equation}
\begin{aligned}
 m_x&=\frac{2\omega\rho}{A}
       \left(\cos\theta-\frac{\lambda_w}{\omega}\sin\theta\right),\\
 m_u&=-\frac{\rho}{A}
       \left(\sin\theta+\frac{\lambda_w}{\omega}\cos\theta\right).
\end{aligned}
\label{eq:demodulators}
\end{equation}

\subsection{Nominal closed-loop system}
The washout filter has state $w$ and output $r_J=J-w$.
We pass the demodulated signals $m_xr_J$ and $m_ur_J$ through
identical cascades of three first-order low-pass filters. Their
outputs $q_3$ and $p_3$ enter the feedback law.
The proposed nominal closed loop, denoted by $\Sigma_{A,\omega}$, is
\begin{equation}
\begin{aligned}
 \dot x&=f(x)+g(x)u,\qquad J=\phi(x,u),\\
 \dot w&=\lambda_w r_J,\\
 \dot q_1&=\lambda(m_x r_J-q_1),\\
 \dot q_j&=\lambda(q_{j-1}-q_j),\qquad j=2,3,\\
 \dot p_1&=\lambda(m_u r_J-p_1),\\
 \dot p_j&=\lambda(p_{j-1}-p_j),\qquad j=2,3,\\
 \dot\nu&=-k_Iq_3-k_Ep_3,
\end{aligned}
\label{eq:closed-loop}
\end{equation}
with \eqref{eq:phase}--\eqref{eq:demodulators}. Its dynamical state is denoted by
$\Xi=(x,q,p,\nu,w)\in\R^{n+8}$. The phase of the dither signal, $\theta(t)$, is prescribed analytically
and is not added as a state.

The state-direction channel supplies proportional-integral action
through $-k_Pq_3$ and $-k_Iq_3$. The input channel adds $-k_Ep_3$
to the integral-state dynamics. The outputs $q_3$ and $p_3$ are
dynamic filtered signals, whose averaged evolution is retained in
the stability analysis.

\begin{remark}
\label{rem:filter-order}
The order of the state-direction filter has a specific role in the
averaging analysis. Its demodulator contains a factor $\omega/A$, so
the first filter state can retain an oscillatory component that does
not vanish as $\omega$ increases at fixed $A$. In
Section~\ref{sec:averaged}, this component is represented by the
centered periodic correction $\chi$ in
\eqref{eq:centered-correction}, with $q_1=s_1+\chi$.
Taking feedback from $q_3$ leaves $\beta=\nu-k_Pq_3$ unchanged by
this correction and gives
\[
 \dot\beta=-k_Iq_3-k_Ep_3-k_P\lambda(q_2-q_3).
\]
This expression has no explicit phase dependence at fixed corrected
coordinates. Since $\chi$ is centered, the term
$\chi_\beta\dot\beta$ introduced by the coordinate change has zero
phase mean. This property is used to obtain the averaged
state-direction channel in \eqref{eq:averaged-loop}.

Each cascade has transfer function
$H_\lambda(s)=[\lambda/(s+\lambda)]^3$. Its unit steady-state gain
preserves constant channel inputs, while its gain at nonzero
multiples of $\omega$ is $O(\omega^{-3})$ for fixed $\lambda$.
The input channel uses the same cascade to provide matching
filtering dynamics. The additional filter states also affect the
transient response and stability, so their dynamics remain in the
averaged model and the gains must satisfy the subsequent stability
conditions. The analysis establishes sufficiency for this
architecture.
\end{remark}

For an initial pair $(x_0,\beta_0)\in\mathcal K$, let $x(0)=x_0$
and initialize the controller by
\begin{equation}
\begin{aligned}
 q(0)&=p(0)=0,\\
 \nu(0)&=\beta_0,\\
 w(0)&=J(0).
\end{aligned}
\label{eq:initialization}
\end{equation}
Since $\rho(0)=0$, the applied input initially equals $\beta_0$, and
the measured cost is $J(0)=\phi(x_0,\beta_0)$. The controller
initialization therefore uses only the selected baseline and the
measured initial cost{. The optimizing pair $(x^\ast,u^\ast)$
is not a separate input to this initialization.}

It also fixes all controller initial states, which justifies why
\eqref{eq:objective} is written in terms of $e(0)$ alone.
Under \cref{ass:regularity}, the nominal closed-loop system has a
unique maximal solution for each admissible initial condition and
each fixed choice of $A,\omega>0$.

The terms proportional to $\lambda_w/\omega$ in
\eqref{eq:demodulators} compensate for the gain and phase changes
introduced by the washout filter at the probing frequency.
To see this, consider a settled periodic response. Let
$C\cos\theta+S\sin\theta$ and
$\widetilde C\cos\theta+\widetilde S\sin\theta$ denote the fundamental
components of the filter input and output, respectively.
The transfer function $H_w(s)=s/(s+\lambda_w)$ gives
$C=\widetilde C-(\lambda_w/\omega)\widetilde S$ and
$S=\widetilde S+(\lambda_w/\omega)\widetilde C$.
The sine and cosine combinations in \eqref{eq:demodulators}
implement these relations.

\section{Averaged closed-loop system}
\label{sec:averaged}
We define the semicircle-smoothed objective
\begin{equation}
 \phi_a(x,\beta)=\frac{2}{\pi}\int_{-1}^{1}
 \phi(x,\beta+as)\sqrt{1-s^2}\,\dd s,
 \qquad a\ge0.
 \label{eq:smoothed-cost}
\end{equation}
For each fixed smoothing amplitude $a$, we set
$\ell_a(x,\beta)=D_x\phi_a(x,\beta)g(x)$. The corresponding
smoothed input sensitivity is
\[
\begin{aligned}
 \sigma_a(x,\beta)
 &:=\frac{2}{\pi}\int_{-1}^{1}
 \sigma(x,\beta+as)\sqrt{1-s^2}\,\dd s\\
 &=\tfrac12\partial_\beta\phi_a(x,\beta).
\end{aligned}
\]
The last equality follows by differentiating \eqref{eq:smoothed-cost}
with $x$ and $a$ held fixed. Here $\beta$ is the centre of the input
smoothing interval, and the subscript $a$ labels the smoothing
amplitude. Thus $\sigma_a$ is the smoothed version of the input
sensitivity $\sigma$ in \eqref{eq:sensitivities}. At $a=0$, we recover
$\phi_0(x,\beta)=\phi(x,\beta)$,
$\ell_0(x,\beta)=\ell(x,\beta)$, and
$\sigma_0(x,\beta)=\sigma(x,\beta)$.
The high pass filter uses the distinct ordinary phase mean
\[
 \mathcal H_a\phi(x,\beta)
 =\avg{\phi(x,\beta-a\sin\theta)}.
\]
With $a(t)=A\rho(t)$, the averaged closed loop is
\begin{equation}
\begin{aligned}
 \bar\beta&=\bar\nu-k_P\bar q_3,\\
 \dot{\bar x}&=f(\bar x)+g(\bar x)\bar\beta,\\
 \dot{\bar q}_1
 &=\lambda[\rho^2\ell_a(\bar x,\bar\beta)-\bar q_1],\\
 \dot{\bar q}_j&=\lambda(\bar q_{j-1}-\bar q_j),\quad j=2,3,\\
 \dot{\bar p}_1
 &=\lambda[\rho^2\sigma_a(\bar x,\bar\beta)-\bar p_1],\\
 \dot{\bar p}_j&=\lambda(\bar p_{j-1}-\bar p_j),\quad j=2,3,\\
 \dot{\bar\nu}&=-k_I\bar q_3-k_E\bar p_3,\\
 \dot{\bar w}&=\lambda_w[\mathcal H_a\phi(\bar x,\bar\beta)-\bar w].
\end{aligned}
\label{eq:averaged-loop}
\end{equation}
Both the factor $\rho^2$ and the smoothing width $a=A\rho$ retain the
startup dependence. All controller states remain in
\eqref{eq:averaged-loop}.

To proceed with the averaging step, we first define the corrected
coordinates. Set $\epsilon=\omega^{-1}$ and $a=A\rho(t)$, and let
$\Phi_s^g$ denote the local flow generated by $g$.
The corrected plant coordinate is
\[
 z=\Phi_{-\epsilon a\cos\theta}^g(x),
\]
or equivalently $x=\Phi_{\epsilon a\cos\theta}^g(z)$.
This change removes the leading plant oscillation induced by the
input dither.

For fixed $(z,\beta,w,\rho)$, define
\[
 I(v)=\int_0^v[\phi(z,\beta-A\rho r)-w]\,\dd r,
 \qquad |v|\le1,
\]
and the centered periodic correction
\begin{equation}
 \chi=\frac{2\lambda\rho}{A}
       [I(\sin\theta)-\avg{I(\sin\theta)}].
 \label{eq:centered-correction}
\end{equation}
The phase average holds $z,\beta,w,\rho$ fixed, so $\avg{\chi}=0$.
The corrected first-filter coordinate is
$s_1=q_1-\chi(z,\beta,w,\rho,\theta)$. This correction cancels
the leading oscillatory forcing in the $q_1$ equation and need
not vanish as $\omega\to\infty$. 

The remaining states are unchanged. The corrected state is
$Y=(z,s_1,q_2,q_3,p_1,p_2,p_3,\nu,w)\in\R^{n+8}$, and
$\mathcal F_{\epsilon,A}(t,Y,\theta)$ denotes its exact vector field,
with $\epsilon=\omega^{-1}$.
If this field extends to $\epsilon=0$, we define
$G_A(t,Y,\theta)=\mathcal F_{0,A}(t,Y,\theta)$ and, for $\epsilon>0$,
\[
 R_{\epsilon,A}(t,Y,\theta)
 :=\frac{\mathcal F_{\epsilon,A}(t,Y,\theta)
             -\mathcal F_{0,A}(t,Y,\theta)}{\epsilon}.
\]
The leading field $G_A$ is independent of $\epsilon$ but generally
depends on the phase $\theta$. The term $\epsilon R_{\epsilon,A}$
is the remainder in the exact corrected dynamics. The existence of
the extension and the required bounds are established below.

All bounds are taken on fixed compact corrected-state neighborhoods
corresponding to the chosen state--baseline region. Uniformity refers
to $t\ge0$, $\theta\in[0,2\pi]$, and sufficiently small
$\epsilon>0$, for each fixed $A>0$. The constants may depend on $A$.
Partial time derivatives are taken with $Y$ and $\theta$ fixed.
We denote the frozen phase mean by $\overline G_A:=\avg{G_A}$.
In \eqref{eq:averaged-loop}, $\bar x$ and $\bar q_1$ are the
averaged counterparts of $z$ and $s_1$, respectively.
\begin{proposition}
\label{prop:average}
Under \cref{ass:regularity}, fix a compact state--baseline region
$\mathcal C$ satisfying \eqref{eq:expanded-domain} and
$0<A\le A_{\max}$. For sufficiently small $\epsilon>0$, the nominal
system admits the locally invertible $C^2$, $2\pi$-periodic
coordinate change described above. Its exact field extends
differentiably to $\epsilon=0$, and
\begin{equation}
 \dot Y=G_A(t,Y,\theta)+\epsilon R_{\epsilon,A}(t,Y,\theta)
 \label{eq:bounded-field}
\end{equation}
with $\dot\theta=\epsilon^{-1}$. The fields $G_A$ and
$R_{\epsilon,A}$ are $2\pi$-periodic in $\theta$ and, together
with their first partial derivatives in $(t,Y,\theta)$, are
uniformly bounded in the stated sense. Moreover, $\overline G_A$
is the vector field in \eqref{eq:averaged-loop}.
\end{proposition}
\begin{IEEEproof}
Write $c=\cos\theta$ and $u_\theta=\beta-a\sin\theta$.
The compact margin in \eqref{eq:expanded-domain} ensures that the
local flow and its inverse are defined for
$|\epsilon ac|\le\epsilon A$ when $\epsilon$ is sufficiently small.
The remaining correction is a translation in $q_1$, so the full
coordinate change is $C^2$ and locally invertible.

Differentiating the plant transformation and using
$D_z\Phi_s^g(z)g(z)=g(\Phi_s^g(z))$ gives $\dot z=F_\epsilon$, where
\[
\begin{aligned}
 F_\epsilon={}&[D_z\Phi_{\epsilon ac}^g(z)]^{-1}
               f(\Phi_{\epsilon ac}^g(z))\\
 &+g(z)\beta-\epsilon A\dot\rho c\,g(z).
\end{aligned}
\]
At $\epsilon=0$, $F_0=f(z)+g(z)\beta$.
Also, $\dot\beta=B(Y)$, where
$B(Y)=-k_Iq_3-k_Ep_3-k_P\lambda(q_2-q_3)$
is independent of phase at fixed $Y$.

Set $\Delta_\epsilon=
\phi(\Phi_{\epsilon ac}^g(z),u_\theta)-\phi(z,u_\theta)$.
From \eqref{eq:centered-correction},
$\chi_\theta=2\lambda\rho[\phi(z,u_\theta)-w]c/A$
and $\chi_w=-2\lambda\rho\sin\theta/A$.
In $\dot s_1$, the term $-\epsilon^{-1}\chi_\theta$ cancels the
leading singular forcing, while $-\chi_w\dot w$ cancels the
washout correction, including its $\Delta_\epsilon$ contribution.
The resulting exact equation is
\begin{equation}
\begin{aligned}
 \dot s_1={}&\lambda\left[
       \frac{2\rho c}{A}\frac{\Delta_\epsilon}{\epsilon}
       -s_1-\chi\right]\\
 &-\chi_zF_\epsilon-\chi_\beta B-\chi_\rho\dot\rho.
\end{aligned}
\label{eq:corrected-q1}
\end{equation}

The fundamental theorem of calculus along the flow gives
\[
 \frac{\Delta_\epsilon}{\epsilon}
 =ac\int_0^1
 \ell\bigl(\Phi_{\tau\epsilon ac}^g(z),u_\theta\bigr)\,\dd\tau.
\]
This expression extends differentiably to $\epsilon=0$, with value
$ac\,\ell(z,u_\theta)$. The remaining transformed equations contain
no singular coefficient, so $\mathcal F_{\epsilon,A}$ extends
differentiably to $\epsilon=0$. Its normalized remainder satisfies
\[
 R_{\epsilon,A}
 =\int_0^1
 \left.\partial_\eta\mathcal F_{\eta,A}
 \right|_{\eta=\tau\epsilon}\,\dd\tau.
\]
The local flow regularity, \cref{ass:regularity}, and the bounded
startup derivatives bound this integrand and its first partial
derivatives in $(t,Y,\theta)$ uniformly on the prescribed compact
neighborhood. They also bound $G_A=\mathcal F_{0,A}$ and its first
partial derivatives. All expressions are periodic in $\theta$.
This proves \eqref{eq:bounded-field} and the stated uniform bounds.

Since $\chi$ and its derivatives in $z,\beta,w,\rho$ are centered,
and $F_0$, $B$, and $\dot\rho$ are phase independent, the terms
involving these derivatives vanish in the leading phase mean of
\eqref{eq:corrected-q1}.
Changing variables $r=-\sin\theta$ and integrating
$\partial_\theta[\phi(z,u_\theta)\cos\theta]$ over a period give,
for $a>0$,
\[
\begin{aligned}
 2\avg{\ell(z,u_\theta)c^2}&=\ell_a(z,\beta),\\
 -a^{-1}\avg{\phi(z,u_\theta)\sin\theta}
 &=\sigma_a(z,\beta).
\end{aligned}
\]
The identities extend continuously to $a=0$, so the averaged
first-filter forcings are $\lambda\rho^2\ell_a$ and
$\lambda\rho^2\sigma_a$. Centering also removes $\chi$ from the
$q_2$ equation. The remaining means follow directly, with the
washout equation using $\mathcal H_a\phi$. Thus $\overline G_A$
is the field in \eqref{eq:averaged-loop}.
\end{IEEEproof}
In \eqref{eq:averaged-loop}, $\bar x$ and $\bar q_1$ correspond to the
corrected coordinates $z$ and $s_1$. In particular, $\bar q_1$ need not
approximate the raw $q_1$ pointwise, since the correction in
\eqref{eq:centered-correction} need not vanish as $\omega\to\infty$.
At $t=0$, both coordinate changes are the identity, so the averaged
system inherits \eqref{eq:initialization}. The semicircle mean in
\eqref{eq:smoothed-cost} and the washout phase mean have different
weights and cannot be interchanged. After establishing stability of
this average, Section~\ref{sec:closeness} proves uniform solution
closeness for \eqref{eq:bounded-field}.

\section{Stability analysis of the averaged closed loop}
\label{sec:averaged-stability}
This section establishes sufficient conditions for the averaged
closed-loop system \eqref{eq:averaged-loop} to converge to an
equilibrium near the optimal steady state. We first consider
constant dither amplitude and derive a matrix inequality that
guarantees exponential stability on a prescribed region.
The condition uses a common quadratic contraction metric
\cite{LohmillerSlotine1998} and accounts for the plant dynamics,
the objective derivatives, and both controller filter chains.
We then bound the displacement of the averaged equilibrium from
the optimum by a constant times $A^2$ and identify initial
conditions whose trajectories remain in the region during
the prescribed probing startup.

\subsection{Regional stability condition}
Let $X=(\bar x,\bar q,\bar p,\bar\nu)\in\R^{n+7}$ be the averaged
state, with $X^\ast=(x^\ast,0,0,u^\ast)$ and
$\bar\beta=\bar\nu-k_P\bar q_3$. 
For each constant $a\ge0$, let $F_a(X)$ denote the vector field
for $X$ obtained from \eqref{eq:averaged-loop} by setting
$\rho(t)\equiv1$ and $A=a$. Thus $\dot X=F_a(X)$ describes the
averaged plant and controller dynamics for a probing signal
of constant amplitude $a$. The high pass filter equation is a scalar cascade that is treated separately.
These are constant-envelope members of the same averaged family.

Let $e_1,e_3$ be the first and third coordinate vectors in $\R^3$, and define
\[
 T=\begin{bmatrix}-1&0&0\\1&-1&0\\0&1&-1\end{bmatrix}.
\]
The matrix $\lambda T$ describes the homogeneous dynamics of each
three-stage filter cascade, while $e_1$ places the sensitivity input
in its first stage. With $\bar\beta=\bar\nu-k_Pe_3^\top\bar q$,
the averaged vector field has the compact form
\begin{equation}
 F_a(X)=
 \begin{bmatrix}
 f(\bar x)+g(\bar x)\bar\beta\\
 \lambda T\bar q+\lambda e_1\ell_a(\bar x,\bar\beta)\\
 \lambda T\bar p+\lambda e_1\sigma_a(\bar x,\bar\beta)\\
 -k_Ie_3^\top\bar q-k_Ee_3^\top\bar p
 \end{bmatrix}.
 \label{eq:averaged-core-vector}
\end{equation}
Since $D_{\bar q}\bar\beta=-k_Pe_3^\top$, differentiating either
sensitivity input through the baseline introduces the matrix
$N=e_1e_3^\top$. This matrix maps a variation in the third
state-channel filter coordinate into the first filter equation:
$N\delta\bar q=e_1\delta\bar q_3$.

At $a=0$, the sensitivities reduce to $\ell$ and $\sigma$.
The Jacobian of this zero-amplitude extension of the averaged family
depends on $X$ only through $(\bar x,\bar\beta)$, so we write
$DF_0(X)=\mathcal A(\bar x,\bar\beta)$, where
$\mathcal A(x,v)\in\R^{(n+7)\times(n+7)}$.
For a generic pair $(x,v)$, abbreviate
$A_p=Df(x)+vDg(x)$, $g=g(x)$, $L=D_x\ell(x,v)$,
$d=\ell_u(x,v)$, $S=D_x\sigma(x,v)$, and $r=\sigma_u(x,v)$.
Differentiating \eqref{eq:averaged-core-vector} at $a=0$ gives,
in the block order $(\bar x,\bar q,\bar p,\bar\nu)$,
\begin{equation}
\setlength{\arraycolsep}{2pt}
 \mathcal A(x,v)=
 \begin{bmatrix}
 A_p&-k_Pge_3^\top&0&g\\
 \lambda e_1L&\lambda(T-k_PdN)&0&\lambda d e_1\\
 \lambda e_1S&-\lambda k_PrN&\lambda T&\lambda r e_1\\
 0&-k_Ie_3^\top&-k_Ee_3^\top&0
 \end{bmatrix}.
 \label{eq:core-matrix}
\end{equation}
For nonzero amplitude, the Jacobian is obtained by averaging this
matrix family over the input argument. With
$\mu(\dd s)=(2/\pi)\sqrt{1-s^2}\,\dd s$ on $[-1,1]$,
differentiation under the smoothing integral gives
\begin{equation}
 DF_a(X)=\int_{-1}^1
 \mathcal A(\bar x,\bar\beta+as)\,\mu(\dd s).
 \label{eq:jacobian-mean}
\end{equation}
This identity also holds at $a=0$. The plant block is preserved
exactly even when $g$ depends on $x$, since $\mu$ has unit mass
and zero first moment, and $Df(x)+vDg(x)$ is affine in $v$.

For $P=P^\top\succ0$, write $\norm{z}_P=(z^\top Pz)^{1/2}$.
Given $R>0$ and an amplitude bound $A_c>0$, define
\[
\begin{aligned}
 \Omega_R&=\{X:\norm{X-X^\ast}_P\le R\},\\
 \mathcal C_R&=\{(\bar x,\bar\beta):X\in\Omega_R\},\\
 \mathcal C_R^{A_c}
 &=\{(x,\beta+s):(x,\beta)\in\mathcal C_R,\ |s|\le A_c\}.
\end{aligned}
\]
The expanded set includes the dither excursions. We require
$\mathcal C_R^{A_c}\Subset\mathcal D$ and, for some $\alpha>0$,
\begin{equation}
 \mathcal A(x,v)^\top P+P\mathcal A(x,v)
 \preceq-2\alpha P,
 \qquad (x,v)\in\mathcal C_R^{A_c}.
 \label{eq:metric-condition}
\end{equation}
By \eqref{eq:jacobian-mean}, the same matrix inequality holds for
$DF_a(X)$. Integrating this Jacobian along line segments in the
convex set $\Omega_R$ gives
\begin{equation}
 (X-Y)^\top P\bigl(F_a(X)-F_a(Y)\bigr)
 \le-\alpha\norm{X-Y}_P^2
 \label{eq:one-sided}
\end{equation}
for all $X,Y\in\Omega_R$ and $a\in[0,A_c]$.

For fixed gains and $\alpha$, a sufficient check uses a matrix
polytope enclosing $\mathcal A(x,v)$ on a compact region chosen
independently of $P$. The vertex inequalities are linear matrix
inequalities in $P$.
After solving, we verify that $\mathcal C_R^{A_c}$ lies in that
region. Pointwise Hurwitz stability alone does not guarantee
a common $P$.

Let $h=(\ell,\sigma)^\top$ and $h_a=(\ell_a,\sigma_a)^\top$.
The sensitivity forcing is $H_a(X)=\lambda E h_a(\bar x,\bar\beta)$,
where
\[
 E=
 \begin{bmatrix}
  0_{n\times1}&0_{n\times1}\\
  e_1&0_{3\times1}\\
  0_{3\times1}&e_1\\
  0&0
 \end{bmatrix}
\]
inserts the two inputs into the first stages of the $\bar q$
and $\bar p$ cascades, respectively.
At $X^\ast$, $F_a(X^\ast)=H_a(X^\ast)$ and
$h(x^\ast,u^\ast)=0$. Taylor's formula, symmetry of $\mu$, and
$\int_{-1}^1s^2\mu(\dd s)=1/4$ therefore give
\begin{equation}
 \norm{F_a(X^\ast)}_P\le ba^2
 \label{eq:target-residual}
\end{equation}
for every $a\in[0,A_c]$, where a valid choice is
\[
 b=\frac{\lambda}{8}\norm{P^{1/2}E}
 \sup_{|v-u^\ast|\le A_c}\norm{h_{uu}(x^\ast,v)}.
\]
Here $h_{uu}=(D_x\phi_{uu}\,g,\tfrac12\phi_{uuu})^\top$.
If $h_a(x^\ast,u^\ast)=0$ for all $a\in[0,A_c]$,
we may take $b=0$.

By \cref{ass:regularity} and compactness,
\[
 L_H:=
 \max_{\substack{X\in\Omega_R\\0\le a\le A_c}}
 \norm{P^{1/2}D_XH_a(X)P^{-1/2}}<\infty.
\]
Convexity of $\Omega_R$ then gives
\[
 \norm{H_a(X)-H_a(Y)}_P
 \le L_H\norm{X-Y}_P
\]
for all $X,Y\in\Omega_R$ and $a\in[0,A_c]$.
For the envelope in \eqref{eq:phase}, let
$d_\rho(t)=1-\rho(t)^2$. Then
\begin{equation}
 I_\rho=\int_0^\infty d_\rho(t)\,\dd t
 =t_r\sqrt\pi\left(1-\frac1{2\sqrt2}\right).
 \label{eq:startup-factor}
\end{equation}
Set $M_\rho=e^{L_H I_\rho}$. With $P$, $R$, $A_c$, the controller
gains, and $t_r$ fixed, the constants $b$, $L_H$, $I_\rho$, and
$M_\rho$ are independent of $A\in[0,A_c]$.

\subsection{Stability result}
We now combine the contraction estimate with the smoothing residual
bound to establish convergence of the averaged closed loop.
Fix $A\in(0,A_c]$ and define $\delta_A=bA^2/\alpha$.
The theorem below shows that, if $\delta_A<R$, the averaged system
with constant amplitude has a unique equilibrium in $\Omega_R$
whose distance from $X^\ast$ in the $P$-norm is at most $\delta_A$.

For the prescribed amplitude envelope, $M_\rho$ accounts for
possible transient amplification during startup. Let
$\mathcal K_0\subset\Omega_R$ be a nonempty compact set of initial
states and define
$r_K=\max_{X_0\in\mathcal K_0}\norm{X_0-X^\ast}_P$.
We impose
\begin{equation}
 M_\rho\max\{r_K,\delta_A\}<R.
 \label{eq:startup-margin}
\end{equation}
This condition keeps the startup bound strictly below $R$,
ensuring that averaged trajectories from $\mathcal K_0$ remain
in the region where the preceding estimates apply.

\begin{theorem}
\label{thm:average-stability}
Suppose \cref{ass:target,ass:regularity},
\eqref{eq:metric-condition}, and
$\mathcal C_R^{A_c}\Subset\mathcal D$ hold.
Fix $A\in(0,A_c]$ with $\delta_A<R$.

The system $\dot X=F_A(X)$ has a unique equilibrium
$X_A\in\Omega_R$. Solutions starting in $\Omega_R$ are
complete, remain there, and satisfy
\begin{equation}
\begin{aligned}
 \norm{X_A-X^\ast}_P&\le\delta_A,\\
 \norm{X(t)-X_A}_P
 &\le e^{-\alpha t}\norm{X(0)-X_A}_P.
\end{aligned}
\label{eq:settled-stability}
\end{equation}

If \eqref{eq:startup-margin} holds, solutions of
\eqref{eq:averaged-loop} with the amplitude envelope $\rho(t)$ defined in \eqref{eq:phase},
$X(0)\in\mathcal K_0$, and $\bar w(0)\in\R$ are complete
and bounded, satisfy $X(t)\in\operatorname{int}\Omega_R$,
and converge to $(X_A,w_A)$. Moreover,
\begin{equation}
 \norm{X(t)-X^\ast}_P
 \le M_\rho\bigl[
 e^{-\alpha t}\norm{X(0)-X^\ast}_P
 +\delta_A(1-e^{-\alpha t})\bigr].
 \label{eq:startup-estimate}
\end{equation}
Here $w_A=\mathcal H_A\phi(x_A,\beta_A)$, with
$\beta_A=\nu_A-k_Pq_{3,A}$.
\end{theorem}

\begin{IEEEproof}
Let $r=\norm{X-X^\ast}_P$, and let $D^+$ denote the
upper-right Dini derivative. For $\dot X=F_A(X)$,
\eqref{eq:one-sided} and \eqref{eq:target-residual} give
$D^+r\le-\alpha r+bA^2$.
Since $\delta_A<R$, this derivative is negative on $r=R$.
Thus $\Omega_R$ is positively invariant, and local regularity
and compactness imply forward completeness.

For any $\tau>0$, \eqref{eq:one-sided} makes the time-$\tau$
solution map a contraction of $\Omega_R$ into itself
with factor $e^{-\alpha\tau}$.
Its unique fixed point $X_A$ is an equilibrium, since every
point on its trajectory is also fixed by this map.
The bound on $D^+r$ at $X_A$ and contraction toward $X_A$
give \eqref{eq:settled-stability}.

For the prescribed amplitude envelope, the averaged equations
are $\dot X=F_{A\rho}(X)-d_\rho H_{A\rho}(X)$.
At $X^\ast$, this field equals $\rho^2H_{A\rho}(X^\ast)$
and has norm at most $bA^2\rho^4$.
Using \eqref{eq:one-sided} and the Lipschitz constant $L_H$
therefore gives
\begin{equation}
 D^+r\le[-\alpha+L_Hd_\rho(t)]r+bA^2\rho(t)^4.
 \label{eq:startup-comparison}
\end{equation}
Scalar comparison, $\rho^4\le1$, and
\eqref{eq:startup-factor} yield \eqref{eq:startup-estimate}
while $X(t)\in\Omega_R$.
Its right-hand side is bounded by
$M_\rho\max\{r_K,\delta_A\}<R$, so no first exit is possible.
Hence $X$ is complete and bounded.
The high-pass filter state is also complete and bounded,
since its scalar linear equation is stable and has bounded input.

Boundedness of $\partial_aF_a$ and $H_a$ on
$\Omega_R\times[0,A_c]$, together with
$A(1-\rho)\le A_c d_\rho$, gives a finite constant $C_s$ such that
\[
 \norm{F_{A\rho}(X)-d_\rho H_{A\rho}(X)-F_A(X)}_P
 \le C_s d_\rho(t)
\]
uniformly on $\Omega_R$.
Applying \eqref{eq:one-sided} relative to $X_A$ and
integrating yields
\begin{equation}
\begin{aligned}
 \norm{X(t)-X_A}_P
 &\le e^{-\alpha t}\norm{X(0)-X_A}_P\\
 &+C_s\int_0^t e^{-\alpha(t-s)}d_\rho(s)\,\dd s.
\end{aligned}
\label{eq:startup-limit}
\end{equation}
The convolution tends to zero since $d_\rho$ is integrable,
so $X(t)\to X_A$.
Continuity gives
$\mathcal H_{A\rho(t)}\phi(\bar x(t),\bar\beta(t))\to w_A$.
The stable high-pass filter state equation then implies
$\bar w(t)\to w_A$.
\end{IEEEproof}

For $\rho\equiv1$, $(X_A,w_A)$ is exponentially stable with
any positive rate strictly below $\min\{\alpha,\lambda_w\}$.
The equilibrium satisfies
\[
\begin{aligned}
 f(x_A)+g(x_A)\beta_A&=0,\\
 k_I\ell_A(x_A,\beta_A)+k_E\sigma_A(x_A,\beta_A)&=0.
\end{aligned}
\]
The second identity is a weighted sensitivity balance and need
not imply stationarity of $\phi_A$ on the plant equilibrium set.

Define the linear map $C$ by
$e_{\rm av}=C(X-X^\ast)=(\bar x-x^\ast,\bar\beta-u^\ast)$.
For the initialization in \eqref{eq:initialization}, the linear
injection $E_0$ satisfies
$X(0)-X^\ast=E_0e(0)=(x_0-x^\ast,0,0,\beta_0-u^\ast)$.
With $c_o=\norm{CP^{-1/2}}$ and $c_0=\norm{P^{1/2}E_0}$,
\eqref{eq:startup-estimate} and convergence to $X_A$ give
\begin{equation}
\begin{aligned}
 \norm{e_{\rm av}(t)}
 &\le c_oc_0M_\rho e^{-\alpha t}\norm{e(0)}+c_oM_\rho\delta_A(1-e^{-\alpha t}),\\
 \lim_{t\to\infty}\norm{e_{\rm av}(t)}
 &\le c_o\delta_A.
\end{aligned}
\label{eq:averaged-performance}
\end{equation}
The limiting bound follows from \eqref{eq:settled-stability},
so it contains no startup factor. If \eqref{eq:startup-margin}
holds at some $A_0\in(0,A_c]$, the same $c_o,c_0,M_\rho,b,\alpha$
apply for every $0<A\le A_0$.

\begin{remark}
\label{rem:fixed-curvature}
For $\phi(x,u)=h_0(x)+c(x)u+ru^2$ with constant $r>0$,
semicircle smoothing gives $\phi_a=\phi+ra^2/4$.
Hence $\ell_a=\ell$ and $\sigma_a=\sigma$, so $b=0$ is admissible.
Under the contraction and startup conditions of
\cref{thm:average-stability}, $X_A=X^\ast$ and the averaged core
converges exactly to $X^\ast$.
\end{remark}
\section{Averaging analysis}
\label{sec:closeness}
This section establishes closeness of solutions of the nominal
closed-loop system \eqref{eq:closed-loop} and the averaged system
\eqref{eq:averaged-loop}, with both systems using the prescribed
amplitude envelope $\rho(t)$ and initialization
\eqref{eq:initialization}.
Under the preceding stability conditions, we show that, for each
fixed $A>0$ and sufficiently large $\omega$, the corresponding
plant states and input baselines remain $O(1/\omega)$ apart
for all $t\ge0$, uniformly in the initial probing phase $\theta_0$.
For the first filter, the comparison uses the corrected coordinate
$s_1=q_1-\chi$ from \eqref{eq:centered-correction}, since $\chi$
need not vanish as $\omega\to\infty$.

\subsection{A bounded perturbation of the average}
We apply a periodic near-identity change of coordinates to
\eqref{eq:bounded-field} to obtain the averaged dynamics
plus a remainder of order $\epsilon=\omega^{-1}$,
following \cite{SandersVerhulstMurdock2007}.
Let $\overline G_A(t,Y)=\avg{G_A(t,Y,\theta)}$ denote
the resulting averaged vector field.
It is given by \eqref{eq:averaged-loop}, including the
high-pass filter equation, in the coordinate order of $Y$
defined in \cref{prop:average}.

\begin{lemma}
\label{lem:averaging-change}
Under the hypotheses of \cref{prop:average}, there exists
a map $U_A$, $2\pi$-periodic in $\theta$, such that, for
sufficiently small $\epsilon>0$, the change
\begin{equation}
 Y=Z+\epsilon U_A(t,Z,\theta)
 \label{eq:averaging-change}
\end{equation}
transforms \eqref{eq:bounded-field} into
\begin{equation}
 \dot Z=\overline G_A(t,Z)
       +\epsilon\mathcal R_{\epsilon,A}(t,Z,\theta).
 \label{eq:perturbed-average}
\end{equation}
On the specified compact sets,
$U_A,D_ZU_A,\partial_tU_A,\mathcal R_{\epsilon,A}$
are uniformly bounded in time, phase, and sufficiently small
$\epsilon$. The remainder is locally Lipschitz in $Z$.
Moreover,
\begin{equation}
\begin{aligned}
 U_A(0,Z,\theta)&=0,\\
 U_A^{(z)}=U_A^{(q_3)}=U_A^{(\nu)}&=0.
\end{aligned}
\label{eq:primitive-structure}
\end{equation}
\end{lemma}

\begin{IEEEproof}
We let $\widetilde G_A=G_A-\overline G_A$ and define
\[
 V_A(t,Z,\theta)
 =\int_0^\theta\widetilde G_A(t,Z,s)\,\dd s.
\]
The zero phase mean of $\widetilde G_A$ makes $V_A$ periodic.
Thus $U_A=V_A-\avg{V_A}$ is periodic and satisfies
$\partial_\theta U_A=\widetilde G_A$.
The bounds in \cref{prop:average} give uniform bounds on
$U_A,D_ZU_A,\partial_tU_A$, with $\partial_t$ taken at
fixed phase.

These bounds and the positive neighborhood margin imply
the existence of $\epsilon_A>0$ such that, for every
$0<\epsilon\le\epsilon_A$, we have 
$\epsilon\norm{D_ZU_A}\le1/2$ and
$Z+s\epsilon U_A$ remains in the prescribed neighborhood
for all $s\in[0,1]$.
These statements hold uniformly in time and phase on the
fixed compact set.
Consequently, \eqref{eq:averaging-change} is locally invertible,
with $\norm{(I+\epsilon D_ZU_A)^{-1}}\le2$.

With $U_A$ evaluated at $(t,Z,\theta)$, we define
\[
 K_{\epsilon,A}
 =\int_0^1
 D_YG_A(t,Z+s\epsilon U_A,\theta)U_A\,\dd s.
\]
Differentiating \eqref{eq:averaging-change} and using
$\dot\theta=\epsilon^{-1}$ gives
\eqref{eq:perturbed-average}, where
\begin{equation}
\begin{aligned}
 \mathcal R_{\epsilon,A}
 ={}&(I+\epsilon D_ZU_A)^{-1}
 \bigl[K_{\epsilon,A}-\partial_tU_A-D_ZU_A\overline G_A(t,Z)\\
 &\hspace{1.2in}+R_{\epsilon,A}(t,Z+\epsilon U_A,\theta)\bigr].
\end{aligned}
\label{eq:averaging-residual}
\end{equation}
By \cref{prop:average}, $G_A$, $D_YG_A$, and
$R_{\epsilon,A}$ are uniformly bounded on the prescribed
neighborhood. Averaging $G_A$ therefore bounds $\overline G_A$,
while the integral defining $K_{\epsilon,A}$ and the bound
on $U_A$ give a uniform bound on $K_{\epsilon,A}$.
Together with the bounds on $D_ZU_A$, $\partial_tU_A$, and
$(I+\epsilon D_ZU_A)^{-1}$, equation
\eqref{eq:averaging-residual} yields a uniform bound on
$\mathcal R_{\epsilon,A}$.
Its local Lipschitz continuity in $Z$ follows from
\cref{ass:regularity}.

At $t=0$, $\rho(0)=\dot\rho(0)=0$, so $G_A$ is independent
of $\theta$ and $U_A(0,Z,\theta)=0$.
The $z,q_3,\nu$ components of $G_A$ are phase independent
for all $t$, so the corresponding components of $U_A$
vanish. This proves \eqref{eq:primitive-structure}.
\end{IEEEproof}

\subsection{Uniform comparison on the {prescribed region}}
The perturbation representation \eqref{eq:perturbed-average}
holds on the prescribed compact neighborhoods. We now use the
stability and startup estimates to keep trajectories in these
neighborhoods and obtain an $O(\omega^{-1})$ comparison for all
$t\ge0$. For each fixed $A\in(0,A_c]$ and sufficiently large
$\omega$, the bounds are uniform over the chosen initial set
and all initial dither phases. The constants may depend on $A$.

Let $\mathcal K$ be a compact set of initial pairs
$(x_0,\beta_0)$. Under \eqref{eq:initialization}, the corresponding
initial set for the averaged core is
\[
 \mathcal K_0
 =\{(x_0,0,0,\beta_0):(x_0,\beta_0)\in\mathcal K\}.
\]
We use the corrected state $Y=(Y_c,Y_w)$, with
$Y_c=(z,s_1,q_2,q_3,p_1,p_2,p_3,\nu)$ and $Y_w=w$.
The product norm
\[
 \norm{Y}_\times=\max\{\norm{Y_c}_P,|Y_w|\}
\]
combines the contraction metric $P$ from
\cref{thm:average-stability} with the scalar norm for the
high-pass filter state.

Let $\overline Y=(\bar x,\bar q,\bar p,\bar\nu,\bar w)$ solve
\eqref{eq:averaged-loop} with the same initialization.
Here $\bar x$ and $\bar q_1$ are the averaged counterparts of
$z$ and $s_1$, respectively. Since $\rho(0)=0$, the corrections
defining $z$ and $s_1$ vanish initially, giving
$Y(0)=\overline Y(0)$.

To compare the original first-filter state $q_1=s_1+\chi$, we
evaluate the periodic correction along the averaged trajectory
at the same dither phase:
\[
 \bar\chi(t)=
 \chi(\bar x(t),\bar\beta(t),\bar w(t),\rho(t),\theta(t)).
\]
The corresponding reference for $q_1(t)$ is
$\bar q_1(t)+\bar\chi(t)$, since this correction need not
vanish as $\omega\to\infty$.

\begin{theorem}
\label{thm:uniform-closeness}
Suppose the hypotheses of \cref{thm:average-stability}
and \eqref{eq:startup-margin} hold for $\mathcal K_0$
and fixed $A\in(0,A_c]$.
Initialize both systems by \eqref{eq:initialization}.
There exist constants $C_{Y,A},C_{o,A},C_{q,A}\ge0$
and $\omega_A>0$ such that, for every $\omega\ge\omega_A$,
$(x_0,\beta_0)\in\mathcal K$, and $\theta_0\in[0,2\pi)$,
the nominal solution is complete and bounded,
satisfies $(x(t),u(t))\in\mathcal D$ for all $t\ge0$,
and obeys
\begin{align}
 \sup_{t\ge0}\norm{Y(t)-\overline Y(t)}_\times
 &\le\frac{C_{Y,A}}{\omega},
 \label{eq:corrected-closeness}\\
 \sup_{t\ge0}
 \norm{(x(t)-\bar x(t),\beta(t)-\bar\beta(t))}
 &\le\frac{C_{o,A}}{\omega},
 \label{eq:physical-closeness}\\
 \sup_{t\ge0}
 |q_1(t)-\bar q_1(t)-\bar\chi(t)|
 &\le\frac{C_{q,A}}{\omega}.
 \label{eq:raw-filter-closeness}
\end{align}
\end{theorem}
\begin{IEEEproof}
Equations \eqref{eq:startup-estimate} and
\eqref{eq:startup-margin} give
\[
 \norm{\overline Y_c(t)-X^\ast}_P
 \le r_{\rm av}:=M_\rho\max\{r_K,\delta_A\}<R.
\]
Continuity of $\phi$ on the compact set $\mathcal C_R^{A_c}$
gives the finite bound
$J_R:=\max_{\mathcal C_R^{A_c}}|\phi|$.
The initialization \eqref{eq:initialization} and the
high-pass filter equation imply $|\bar w(t)|\le J_R$.
For $W>J_R$, define $\mathcal Q=\Omega_R\times[-W,W]$.
The averaged trajectory therefore remains strictly inside
$\mathcal Q$.

The inclusion $\mathcal C_R^{A_c}\Subset\mathcal D$
permits a fixed compact neighborhood of $\mathcal Q$
on which \cref{prop:average,lem:averaging-change} apply.
These results give a threshold $\epsilon_{{\rm n},A}>0$
such that both coordinate changes are defined for every
$0<\epsilon\le\epsilon_{{\rm n},A}$.
On this neighborhood, there are finite constants
$B_U,B_c,B_w$ satisfying
$\norm{U_A}_\times\le B_U$,
$\norm{(\mathcal R_{\epsilon,A})_c}_P\le B_c$, and
$|(\mathcal R_{\epsilon,A})_w|\le B_w$,
uniformly in time, phase, and $\epsilon$ in this range.

Define $j_a(X)=\mathcal H_a\phi(\bar x,\bar\beta)$.
Regularity and compactness give the finite constant
\[
 L_J:=
 \max_{\substack{X\in\Omega_R\\0\le a\le A_c}}
 \norm{D_Xj_a(X)P^{-1/2}}.
\]
Convexity of $\Omega_R$ then implies
$|j_a(X)-j_a(\widetilde X)|
 \le L_J\norm{X-\widetilde X}_P$
for all $X,\widetilde X\in\Omega_R$ and $a\in[0,A_c]$.

Both coordinate changes are the identity at $t=0$.
Let $Z$ solve \eqref{eq:perturbed-average} with
$Z(0)=Y(0)=\overline Y(0)$.
Until its first possible exit from $\mathcal Q$, define
$e_c(t)=\norm{Z_c(t)-\overline Y_c(t)}_P$.
For the averaged field $F_{A\rho}-d_\rho H_{A\rho}$,
\eqref{eq:one-sided} and the Lipschitz bound $L_H$ give
\begin{equation}
 D^+e_c
 \le[-\alpha+L_Hd_\rho(t)]e_c+\epsilon B_c.
 \label{eq:closeness-comparison}
\end{equation}
Scalar comparison, $e_c(0)=0$, and
\eqref{eq:startup-factor} yield
$e_c(t)\le\epsilon K_c$, where
$K_c=M_\rho B_c/\alpha$.

For the high-pass filter state, variation of constants
and the Lipschitz bound $L_J$ give
\[
 |Z_w(t)-\bar w(t)|
 \le\int_0^t e^{-\lambda_w(t-s)}
       [\lambda_w L_J e_c(s)+\epsilon B_w]\,\dd s.
\]
Thus, with $K_w=L_JK_c+B_w/\lambda_w$, the two error
bounds are
\begin{equation}
\begin{aligned}
 e_c(t)&\le\epsilon K_c,\\
 |Z_w(t)-\bar w(t)|&\le\epsilon K_w.
\end{aligned}
\label{eq:slow-closeness}
\end{equation}
Set $K=\max\{K_c,K_w\}$ and
$\Delta=\min\{R-r_{\rm av},W-J_R\}>0$.
The averaged trajectory remains at least a distance
$\Delta$ from the boundary of $\mathcal Q$ in the product norm.

A threshold for $\epsilon$, denoted by $\epsilon_{{\rm n},A}$, may be reduced, if necessary,
so that $\bigl(\Phi_{\epsilon a\cos\theta}^g(z),\beta-a\sin\theta\bigr)
\in\mathcal D$ for every $Y\in\mathcal Q$, $0\le a\le A$, and $0<\epsilon\le\epsilon_{{\rm n},A}$, uniformly in $\theta$.
This follows from $\mathcal C_R^{A_c}\Subset\mathcal D$.
We then set a bound for $\omega$ as
\begin{equation}
 \omega_A=\max\left\{
 \epsilon_{{\rm n},A}^{-1},\frac{2(B_U+K)}{\Delta}\right\}.
 \label{eq:frequency-margin}
\end{equation}
{While $Z(t)\in\mathcal Q$, \eqref{eq:slow-closeness} gives
$\norm{Z(t)-\overline Y(t)}_\times\le\epsilon K$.}
For $\omega\ge\omega_A$, the expression \eqref{eq:averaging-change} then yields
\[
 \norm{Y(t)-\overline Y(t)}_\times
 \le\epsilon(K+B_U)\le\Delta/2.
\]
Both $Z$ and $Y$ therefore remain at least $\Delta/2$ from
$\partial\mathcal Q$, which excludes a first exit.
The vector field in \eqref{eq:perturbed-average} is continuous
in time, locally Lipschitz in $Z$, and bounded on a neighborhood
of this compact set. Its solution consequently extends past
every finite time, and the preceding estimates hold for all
$t\ge0$.

The exact coordinate formulas $Y=Z+\epsilon U_A$,
$x=\Phi_{\epsilon a\cos\theta}^g(z)$, and
$q_1=s_1+\chi(z,\beta,w,\rho,\theta)$ define a solution of
\eqref{eq:closed-loop}. The uniform bounds on these maps imply
boundedness of all nominal states, and the choice of
$\epsilon_{{\rm n},A}$ ensures $(x(t),u(t))\in\mathcal D$.
Since the coordinate changes are the identity at $t=0$,
uniqueness identifies this solution with the nominal solution
initialized by \eqref{eq:initialization}.
The bound above proves \eqref{eq:corrected-closeness} with
$C_{Y,A}=B_U+K$.

By \eqref{eq:primitive-structure}, the map
$Y=Z+\epsilon U_A$ leaves $z,q_3,\nu$, and hence $\beta$,
unchanged. The flow representation gives
$\norm{x-z}\le\epsilon A G_g$, where $G_g$ bounds $\norm g$
on the compact neighborhood containing the flow segments.
Thus
\[
\begin{aligned}
 \norm{(x-\bar x,\beta-\bar\beta)}
 &\le c_o\norm{Z_c-\overline Y_c}_P+\epsilon A G_g\\
 &\le\epsilon(c_oK_c+A G_g),
\end{aligned}
\]
which proves \eqref{eq:physical-closeness} with
$C_{o,A}=c_oK_c+A G_g$.

For fixed $A\in(0,A_c]$, define
$\Psi_A(Y,\rho,\theta)
=s_1+\chi(z,\nu-k_Pq_3,w,\rho,\theta)$.
The formula \eqref{eq:centered-correction},
\cref{ass:regularity}, and
$\mathcal C_R^{A_c}\Subset\mathcal D$ imply that $\Psi_A$
is continuously differentiable in $Y$ on a neighborhood of
$\mathcal Q$. Its derivative is jointly continuous in
$(Y,\rho,\theta)$ and $2\pi$-periodic in $\theta$.
For the product norm, define
\[
 L_{q,A}:=
 \max_{\substack{Y\in\mathcal Q\\
                 0\le\rho\le1,\ 0\le\theta\le2\pi}}
 \left(\norm{D_{Y_c}\Psi_A P^{-1/2}}
       +|\partial_w\Psi_A|\right),
\]
where the derivatives are evaluated at $(Y,\rho,\theta)$.
This maximum is finite since
$\mathcal Q\times[0,1]\times[0,2\pi]$ is compact.
Convexity of $\mathcal Q$ then gives
\[
 |\Psi_A(Y,\rho,\theta)-\Psi_A(\widetilde Y,\rho,\theta)|
 \le L_{q,A}\norm{Y-\widetilde Y}_\times
\]
for all $Y,\widetilde Y\in\mathcal Q$, uniformly in
$\rho\in[0,1]$ and $\theta$.
At $Y(t)$ and $\overline Y(t)$, with the same $\rho(t)$ and
$\theta(t)$, the two map values are $q_1(t)$ and
$\bar q_1(t)+\bar\chi(t)$, respectively.
Thus \eqref{eq:corrected-closeness} yields
\eqref{eq:raw-filter-closeness} with
$C_{q,A}=L_{q,A}C_{Y,A}$.
\end{IEEEproof}

\section{Nonlocal practical stabilization}
\label{sec:practical-stability}
We establish \eqref{eq:objective} by combining the averaged
stability estimate \eqref{eq:averaged-performance} with
the solution bound \eqref{eq:physical-closeness}.
The controller gains, the amplitude envelope $\rho(t)$,
and $P,\alpha,R,A_c$ are fixed as in
Section~\ref{sec:averaged-stability}.
We first select the probing amplitude to bound the
displacement of the averaged equilibrium, then select
the frequency to bound the difference between nominal
and averaged trajectories.

The initial sets $\mathcal K,\mathcal K_0$ and radius $r_K$
are as in Section~\ref{sec:closeness}. We require
$\mathcal C_R^{A_c}\Subset\mathcal D$ and
\begin{equation}
 M_\rho r_K<R.
 \label{eq:initial-admission}
\end{equation}
Write $e=(x-x^\ast,\beta-u^\ast)$ and set
$\Gamma_0=c_oc_0M_\rho$ and $\Gamma_1=c_oM_\rho b/\alpha$.
For each fixed amplitude satisfying \eqref{eq:startup-margin},
the constants $\omega_A$ and $C_{o,A}$ are those of
\cref{thm:uniform-closeness} and may depend on $A$.

\begin{theorem}
\label{thm:practical-stability}
Suppose \cref{ass:target,ass:regularity},
\eqref{eq:metric-condition}, and
\eqref{eq:initial-admission} hold.
For every $A\in(0,A_c]$ satisfying \eqref{eq:startup-margin}
and every $\omega\ge\omega_A$, nominal solutions initialized
by \eqref{eq:initialization} from $\mathcal K$ are complete,
bounded, and admissible. Uniformly over $\mathcal K$ and
$\theta_0\in[0,2\pi)$, they satisfy
\begin{equation}
\begin{aligned}
 \norm{e(t)}
 &\le\Gamma_0e^{-\alpha t}\norm{e(0)}\\
 &\quad+\Gamma_1A^2(1-e^{-\alpha t})
       +\frac{C_{o,A}}{\omega},\quad t\ge0,\\
 \limsup_{t\to\infty}\norm{e(t)}
 &\le\frac{c_ob}{\alpha}A^2+\frac{C_{o,A}}{\omega}.
\end{aligned}
\label{eq:nominal-performance}
\end{equation}
Consequently, for every $\delta>0$, \eqref{eq:objective} holds
for all sufficiently small $A>0$ and, for each such $A$,
all sufficiently large $\omega$, with
$b_{\mathcal K}(r,t)=\Gamma_0e^{-\alpha t}r$.
\end{theorem}
\begin{IEEEproof}
For every amplitude satisfying \eqref{eq:startup-margin},
\cref{thm:uniform-closeness} gives completeness,
boundedness, and admissibility when $\omega\ge\omega_A$.
The triangle inequality, \eqref{eq:physical-closeness},
and the transient and limiting estimates in
\eqref{eq:averaged-performance} give
\eqref{eq:nominal-performance}.

For a prescribed $\delta>0$, a suitable amplitude threshold is
\begin{equation}
 A_0(\delta)=
 \begin{cases}
 \displaystyle
 \min\left\{
 A_c,\sqrt{\frac{\alpha R}{2M_\rho b}},
      \sqrt{\frac{\delta}{4\Gamma_1}}
 \right\},& b>0,\\[1mm]
 A_c,& b=0.
 \end{cases}
 \label{eq:amplitude-choice}
\end{equation}
Every $A\in(0,A_0(\delta)]$ satisfies
$M_\rho bA^2/\alpha\le R/2$ and
$\Gamma_1A^2\le\delta/4$.
The first inequality and \eqref{eq:initial-admission}
ensure \eqref{eq:startup-margin}.

For each such fixed $A$, the threshold
\begin{equation}
 \omega_0(A,\mathcal K,\delta)
 =\max\left\{\omega_A,\frac{4C_{o,A}}{\delta}\right\}
 \label{eq:practical-frequency}
\end{equation}
ensures $C_{o,A}/\omega\le\delta/4$ whenever
$\omega\ge\omega_0(A,\mathcal K,\delta)$.
Equation~\eqref{eq:nominal-performance} therefore gives
\begin{equation}
 \norm{e(t)}
 \le\Gamma_0e^{-\alpha t}\norm{e(0)}+\frac{\delta}{2}
 \label{eq:main-practical-estimate}
\end{equation}
for all $t\ge0$, uniformly over $\mathcal K$ and the
initial probing phase.
Thus \eqref{eq:objective} holds with
$b_{\mathcal K}(r,t)=\Gamma_0e^{-\alpha t}r$,
a class-$\mathcal{KL}$ function independent of
$A,\omega,\delta$, and the initial probing phase.
\end{IEEEproof}
The applied input retains the probing signal.
Equations \eqref{eq:input} and
\eqref{eq:nominal-performance} therefore give
\[
 \limsup_{t\to\infty}
 \norm{(x(t)-x^\ast,u(t)-u^\ast)}
 \le A+\frac{c_ob}{\alpha}A^2
       +\frac{C_{o,A}}{\omega}.
\]
\section{{Illustrative examples}}
\label{sec:examples}
{We illustrate the proposed controller using a DC network and a
friction oscillator. The DC network demonstrates stabilization of a
prescribed operating point through a scalar measured cost. The friction
system demonstrates the role of the input channel in selecting the
desired steady state.} In each example,
we compare the nominal and averaged responses under the same
initialization and amplitude envelope.
{For the full two-channel controller in each example, the regional
Lyapunov, domain, and startup conditions of
\cref{thm:practical-stability} have been verified for the stated gains
and initial condition under \eqref{eq:initialization}, uniformly over
$0<A\le A_c=0.05$.}

\subsection{Five-state DC network}
{We use a DC network to demonstrate stabilization of a prescribed
operating point that is unstable under constant input.}
Constant-power loads can destabilize DC networks, while
controlled converters can provide active damping
\cite{Machado2018}.
The example uses a normalized network model with feeder
and converter dynamics motivated by \cite{Malan2023}.
Its five states are the currents $i_1,i_2$ in two feeder
inductors, the voltages $v_1,v_2$ across two bus capacitors,
and the auxiliary converter current $i_a$.
The second bus supplies a constant-power load of unit power,
whose current is $1/v_2$.

With $x=(i_1,v_1,i_2,v_2,i_a)^\top$, the dynamics are
\begin{equation}
\begin{aligned}
 \dot i_1&=\tfrac{2001}{1640}-0.1i_1-v_1,\\
 \dot v_1&=i_1-i_2,\\
 \dot i_2&=v_1-0.1i_2-v_2,\\
 \dot v_2&=i_2-v_2^{-1}+i_a,\\
 \dot i_a&=5(1+u-v_2-0.05i_a).
\end{aligned}
\label{eq:dc-plant}
\end{equation}
The auxiliary converter is bidirectional, with $i_a>0$
corresponding to current injection into the second bus.
Its normalized source voltage is $2$ and its duty ratio
is $(1+u)/2$, giving a controlled voltage $1+u$ and
source power $(1+u)i_a$.

The target equilibrium is
\[x^\ast=(40/41,1841/1640,40/41,41/40,0)^\top\]
with $u^\ast=1/40$.
The corresponding duty ratio is $0.5125$.
At fixed $u=u^\ast$, the linearization has an unstable pair
of complex conjugate eigenvalues with real part $0.343144$.

With $e_x=x-x^\ast$ and $v=u-u^\ast$, the measured cost is
\begin{equation}
\begin{aligned}
 \phi(x,u)={}&\tfrac12(e_{x,1}^2+e_{x,2}^2+e_{x,3}^2
                         +e_{x,4}^2+0.2i_a^2)\\
 &-0.01\log(1-i_a^2)-0.01\log(1-v^2)\\
 &-0.0025\log\!\left(1-(1+u)^2i_a^2\right).
\end{aligned}
\label{eq:dc-cost}
\end{equation}
The operating domain is $v_2>0$, $|i_a|<1$, $|u|<1$,
$|v|<1$, and $|(1+u)i_a|<1$.
The quadratic term measures incremental stored energy.
The logarithmic terms penalize current and source power
utilization and deviation from the preferred input.
The physical duty constraint $|u|<1$ is imposed separately.
The cost is nonnegative and vanishes only at
$(x^\ast,u^\ast)$, where its joint Hessian is
$\operatorname{diag}(1,1,1,1,\tfrac{72081}{320000},\tfrac1{50})
\succ0$.

With $F(z)=(1+z^2)/(1-z^2)^2$, the input curvature
\[
 \phi_{uu}=0.02F(v)+0.005i_a^2F((1+u)i_a)
\]
depends on both the state and input.
The substitution $u\mapsto(1+u)i_a$ is singular at
the target, where $i_a=0$.
{Evaluating \eqref{eq:dc-cost} uses the prescribed references
$(x^\ast,u^\ast)$ and measured current, voltage, and duty signals.
The online controller receives only the resulting scalar value.}

For $g=(0,0,0,0,5)^\top$, the sensitivities used in the
averaged model and stability analysis are
\begin{equation}
\begin{aligned}
 \ell(x,u)&=i_a+\frac{0.1i_a}{1-i_a^2}
       +\frac{0.025(1+u)^2i_a}{1-(1+u)^2i_a^2},\\
 \sigma(x,u)&=\frac{0.01v}{1-v^2}
       +\frac{0.0025(1+u)i_a^2}{1-(1+u)^2i_a^2}.
\end{aligned}
\label{eq:dc-sensitivities}
\end{equation}
The controller parameters are $k_P=0.5$, $k_I=k_E=0.1$,
$\lambda=30$, and $\lambda_w=1$.

At the target, $\ell(x^\ast,u)=0$ and
$\sigma(x^\ast,u)=0.01v/(1-v^2)$ is odd about $u=u^\ast$.
{Symmetric averaging gives $h_a(x^\ast,u^\ast)=0$ for every
$a\in[0,A_c]$. Thus $b=0$ is admissible in
\eqref{eq:target-residual}, and $X_A=X^\ast$.}
The integral bias supplies the nonzero steady command,
with $\nu^\ast=\beta^\ast=u^\ast$.

The amplitude envelope uses $t_r=0.02$.

\begin{figure*}[t]
\centering
\revisioncolor
\includegraphics[width=0.75\textwidth]{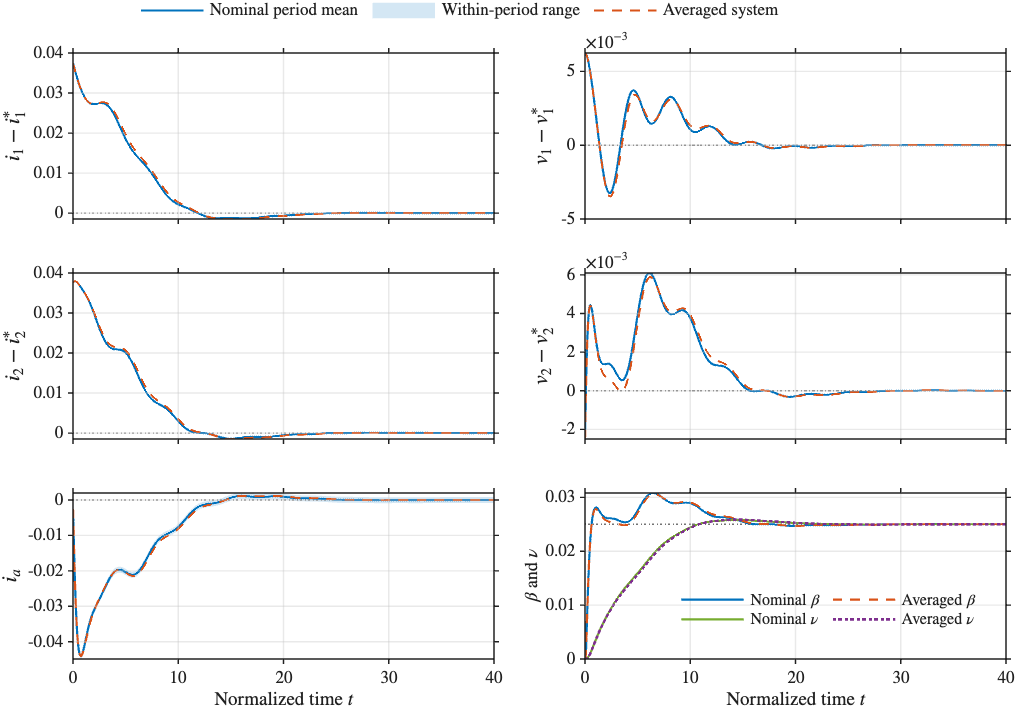}
\caption{{Five-state DC example at $A=0.05$,
$\omega=300$, and $t_r=0.02$. In the first five panels, solid
curves show nominal state-error means over complete probing periods,
shaded bands give sampled within-period ranges, and dashed curves
show the averaged-system state errors. The final panel compares
period means of the input baseline and integral state with their
averaged counterparts. Both systems use the same initialization and
startup envelope.}}
\label{fig:dc-example}
\end{figure*}
\revisioncolor

Figure~\ref{fig:dc-example} shows the response over
$0\le t\le40$ with $A=0.05$, $\omega=300$,
$\beta_0=\nu_0=0$, and
\[
 x_0=x^\ast+(3/80,1/160,3/80,-1/400,-1/400)^\top.
\]
All sampled points lie within the operating domain.
The minimum $v_2$ is $1.0225$, and the
maxima of $|i_a|$, $|u|$, and $|(1+u)i_a|$ are
approximately $0.0448762$, $0.0816413$, and $0.0476052$,
respectively.

For $\omega=300,600,1200$, the RMS values of
$\norm{x-x^\ast}$ are $5.90039\times10^{-4}$,
$2.95560\times10^{-4}$, and $1.49188\times10^{-4}$,
respectively.
These statistics use complete probing periods within
$35\le t\le40$.
Their decrease is consistent with reduced probing ripple,
while the averaged equilibrium remains at the target.

\subsection{Friction-induced oscillation}
\label{sec:friction-example}
We consider a normalized mass-on-moving-belt system with a spring,
viscous damper, and applied control force $u$
\cite{PoppRudolph2004,ThomsenFidlin2003}.
The belt speed is $v_b=1/4$. With $x_1$ denoting displacement and
$x_2$ velocity, the dynamics in the slip regime $x_2<v_b$ are
\begin{equation}
\begin{aligned}
 \dot x_1&=x_2,\\
 \dot x_2&=-x_1-\tfrac1{20}x_2+\mu(v_b-x_2)+u,
\end{aligned}
\label{eq:friction-plant}
\end{equation}
where $\mu(v)=2/5-(9/20)v+(3/5)v^3$.
For constant $u$, \eqref{eq:friction-plant} has the unstable
steady sliding state $x=(19/64+u,0)^\top$.
The target is the zero-force equilibrium
$x^\ast=(19/64,0)^\top$ with $u^\ast=0$.

Writing $a(x,u)$ for the acceleration in \eqref{eq:friction-plant},
we use the measured cost
\begin{equation}
 \phi(x,u)=\tfrac12x_2^2+\tfrac14a(x,u)^2+\tfrac12u^2.
 \label{eq:friction-cost}
\end{equation}
This cost is computed from velocity, acceleration, and actuator force,
and vanishes only at the target. The controller receives only its
scalar value and does not require knowledge of $x_1^\ast$.
{At the target,
$\nabla^2_{(x,u)}\phi(x^\ast,u^\ast)\succ I/4$.}

At every steady sliding state, $\ell=0$ and $\sigma=u/2$.
In the averaged model, the state channel alone therefore cannot
distinguish the target from the other equilibria.
{With $k_E=0$, every steady sliding state extends to an equilibrium of the constant-envelope averaged system, for any choice of the state-channel gains. For $k_E>0$, the
sensitivity balance selects the zero-force equilibrium.}

The gains are $k_P=1$, $k_I=1/2$, $k_E=1$, $\lambda=10$,
and $\lambda_w=1$.
At these gains, removing the state channel destabilizes the averaged
target, although retuning the input-only controller can restore
local stability.

\begin{figure*}[t]
\centering
\revisioncolor
\includegraphics[width=0.75\textwidth]{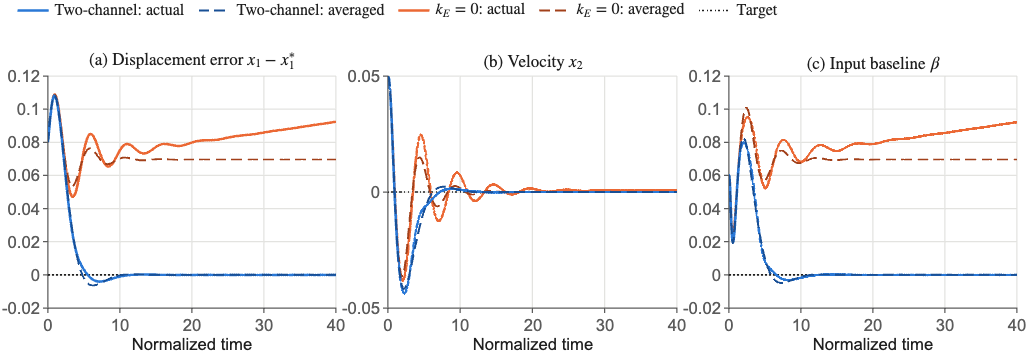}
\caption{\revisioncolor Nominal and averaged responses of the friction
system with both channels and with the input channel removed
($k_E=0$), using $A=0.05$, $\omega=600$, and $t_r=0.02$.}
\label{fig:friction-example}
\end{figure*}

We use $A=0.05$, $t_r=0.02$, and \eqref{eq:initialization}
with $x_0=x^\ast+(0.08,0.05)^\top$ and $\beta_0=0.06$.
Figure~\ref{fig:friction-example} compares the nominal and averaged
responses over $0\le t\le40$ at $\omega=600$, with both channels
and with the input channel removed by setting $k_E=0$.

\revisioncolor

The two-channel controller suppresses the friction-induced oscillations
and brings the state and input baseline close to the target.
The averaged equilibrium remains at the target since
\eqref{eq:friction-cost} has constant input curvature.

With $k_E=0$, the averaged response approaches an equilibrium with
a position offset and a nonzero input baseline, while the nominal
baseline drifts over the simulated interval.
This comparison shows that suppressing oscillations alone does not
ensure selection of the desired steady state.




\section{Conclusion}
\label{sec:conclusion}
We established practical stabilization of a plant equilibrium
that jointly minimizes a state--input cost. The two-channel
controller uses only cost measurements and does not require the
plant to be stable under constant input. The analysis retains
the plant and filter dynamics at nonzero probing amplitude.
Under the stated regional conditions and prescribed initialization
and startup, the plant state and input baseline remain close to
their averaged trajectories for all time when the probing frequency
is sufficiently high for the chosen amplitude. The performance
estimate separates the averaged equilibrium displacement from
the error due to finite probing frequency. {The DC network example
demonstrates stabilization of a prescribed unstable operating point
using a nonseparable cost and a nonzero target input. The target state
and input enter the cost construction.}
The friction example shows the role of the input channel in
selecting the desired steady state when the state sensitivity
vanishes at every plant equilibrium.
{Both examples have zero displacement of the averaged core
equilibrium and do not illustrate a nonzero displacement covered by
the $O(A^2)$ bound.}

\ifdefined\ESCappendices
  \appendices
  \begingroup
\ifdefined\TACchanges\color{revisionblue}\fi
\section{Stability conditions for the friction example}
\label{app:friction-stability}

We verify the regional conditions of
\cref{thm:practical-stability} for the gains in
Section~\ref{sec:friction-example}.
The cost has constant input curvature $\phi_{uu}=3/2$, so
$H_a=H_0$ and $b=0$ by \cref{rem:fixed-curvature}.
It therefore suffices to bound $D_XH_0$ when estimating $L_H$.

Let $\kappa(x_2)=\partial a/\partial x_2
=2/5-(9/5)(1/4-x_2)^2$.
For the friction model, $\ell=x_2+\kappa a/2$ and
$\sigma=a/4+u/2$.
The matrix families $\mathcal A$ and $D_XH_0$ are affine in
$\kappa$ and $d_2:=\partial\ell/\partial x_2
=1+(\kappa'a+\kappa^2)/2$.
On $|x_2|\le1/5$ and $|a(x,u)|\le9/20$, these quantities satisfy
$\kappa\in[71/2000,791/2000]$ and
$d_2\in[5089041/8000000,11541681/8000000]$.
Evaluating the matrix families at the four corners of this
parameter rectangle gives vertices $\mathcal A_i$ and $B_i$,
respectively, for $i=1,\ldots,4$.

In the state order
$(\bar x_1-19/64,\bar x_2,\bar q_1,\bar q_2,\bar q_3,
\bar p_1,\bar p_2,\bar p_3,\bar\nu)$,
choose the symmetric matrix
\[
P=10^{-6}
\begin{bmatrix}
 M_{11}&M_{12}&M_{13}\\
 M_{12}^\top&M_{22}&M_{23}\\
 M_{13}^\top&M_{23}^\top&M_{33}
\end{bmatrix},
\]
where the blocks correspond to consecutive triples of coordinates:
\begingroup
\small
\setlength{\arraycolsep}{3pt}
\[
M_{11}=
\begin{bmatrix}
30139203&1050312&2091490\\
1050312&53604432&-7290429\\
2091490&-7290429&22930970
\end{bmatrix}.
\]
\[
M_{12}=
\begin{bmatrix}
918536&-1114306&1486876\\
-3064769&-17737802&-1982939\\
-31220935&18601893&5270373
\end{bmatrix}.
\]
\[
M_{13}=
\begin{bmatrix}
2462470&724345&-25108887\\
-1743261&-1278990&9235600\\
-5201550&3402632&-4430212
\end{bmatrix}.
\]
\[
M_{22}=
\begin{bmatrix}
121987063&-97732279&-11294722\\
-97732279&116063651&10797833\\
-11294722&10797833&7523809
\end{bmatrix}.
\]
\[
M_{23}=
\begin{bmatrix}
17501058&-18004055&2585191\\
-10540487&20267687&-4049195\\
-8994197&7597961&-3174347
\end{bmatrix}.
\]
\[
M_{33}=
\begin{bmatrix}
35606257&-27473572&-3427447\\
-27473572&34436688&-4500563\\
-3427447&-4500563&46504885
\end{bmatrix}.
\]
\endgroup
The matrix $P$ satisfies $2I\prec P\prec250I$. Exact rational $LDL^\top$ factorizations
verify, at every vertex,
\[
\begin{aligned}
 \mathcal A_i^\top P+P\mathcal A_i&\prec-\tfrac15P,\\
 B_i^\top P B_i&\prec144P.
\end{aligned}
\]
The first inequality is affine in $\mathcal A_i$. The second
is equivalent to $\norm{P^{1/2}B_iP^{-1/2}}<12$, and this norm
bound is preserved by convex combinations.
The inequalities therefore hold throughout the stated region,
giving $\alpha=1/10$ and $L_H\le12$ once the expanded ellipsoid
is shown to lie in that region.

Choose $R=1$ and $A_c=1/20$.
Ellipsoid support bounds obtained from $P^{-1}$ give
$|x_2|<37/200$ and
$|-(x_1-19/64)+\beta|<8/25$ for $X\in\Omega_1$.
Since $\kappa\le791/2000$ on $|x_2|\le1/5$, every dither
excursion $|s|\le A_c$ satisfies
\[
\begin{aligned}
 |a(x,\beta+s)|
 &<\frac8{25}+\frac{791}{2000}\frac{37}{200}+\frac1{20}\\
 &=\frac{177267}{400000}<\frac9{20}.
\end{aligned}
\]
Also, $|x_2|<37/200<1/5<1/4$.
Thus $\mathcal C_1^{1/20}$ lies strictly within both the matrix-test
region and the slip domain, establishing
\eqref{eq:metric-condition} and the required domain inclusion.

For the initialization \eqref{eq:initialization} and initial pairs
satisfying $\norm{E_0e(0)}_P^2\le1/2$, we have $r_K^2\le1/2$.
With $t_r=1/50$, \eqref{eq:startup-factor} gives
$M_\rho\le\exp(12I_\rho)<4/3$.
Consequently, $M_\rho^2r_K^2<8/9<R^2$.
Together with $b=0$, this verifies \eqref{eq:startup-margin}
for every $0<A\le1/20$.
The nominal practical-stability conclusion follows for sufficiently
large probing frequency, as stated in
\cref{thm:practical-stability}.
\endgroup

  \begingroup
\ifdefined\TACchanges\color{revisionblue}\fi
\section{Stability conditions for the DC network}
\label{app:dc-stability}

We verify \eqref{eq:metric-condition} and \eqref{eq:startup-margin}
for the DC network using an explicit common metric.
The gains are $k_P=1/2$,
$k_I=k_E=1/10$, and $\lambda=30$.
All matrix entries and interval endpoints below are rational.
The calculations use the averaged error coordinates
\[
\begin{aligned}
 \xi=X-X^\ast={}&(\bar i_1-40/41,\bar v_1-1841/1640,
                 \bar i_2-40/41,\\
 &\bar v_2-41/40,\bar i_a,\bar q_1,\bar q_2,\bar q_3,
       \bar p_1,\bar p_2,\bar p_3,\bar\nu-1/40)^\top.
\end{aligned}
\]
Let $\varepsilon_j$ denote the $j$th coordinate vector in $\mathbb R^{12}$
and set $c_\beta=\varepsilon_{12}-\varepsilon_8/2$.
Thus $\bar\beta-u^\ast=c_\beta^\top \xi$.

\subsection{Jacobian enclosure}
Consider the outer region
\[
 \mathcal R=\{(x,u):4/5\le v_2\le6/5,
       \ |i_a|\le6/25,\ |u-1/40|\le3/10\}.
\]
Write $v=u-1/40$, $\eta=1+u$, and
$F(s)=(1+s^2)/(1-s^2)^2$. Differentiating
\eqref{eq:dc-sensitivities} gives
\[
\begin{aligned}
 L_5:=\ell_{i_a}
   &=1+\frac{F(i_a)}{10}+\frac{\eta^2F(\eta i_a)}{40},\\
 d:=\ell_u&=\frac{\eta i_a}{20(1-\eta^2i_a^2)^2},\\
 r:=\sigma_u&=\frac{F(v)}{100}
                  +\frac{i_a^2F(\eta i_a)}{400},
\end{aligned}
\]
with $\sigma_{i_a}=d/10$. All other state derivatives of
$\ell$ and $\sigma$ vanish. Set $\gamma=v_2^{-2}$.
In \eqref{eq:core-matrix}, the plant block is
\[
 A_p(\gamma)=
 \begin{bmatrix}
 -1/10&-1&0&0&0\\
 1&0&-1&0&0\\
 0&1&-1/10&-1&0\\
 0&0&1&\gamma&1\\
 0&0&0&-5&-1/4
 \end{bmatrix}.
\]
If $e_5$ denotes the fifth coordinate vector in $\mathbb R^5$,
then $g=5e_5$, $L=L_5e_5^\top$, and $S=(d/10)e_5^\top$.
Consequently, \eqref{eq:core-matrix} defines an affine matrix
family $\mathcal A(\gamma,L_5,d,r)$.

On $\mathcal R$, $29/40\le\eta\le53/40$ and
$|\eta i_a|\le159/500<1$.
The function $F$ is even and increasing on $[0,1)$.
It follows that
\[
\begin{aligned}
 L_5&\ge 1+\frac1{10}+\frac{(29/40)^2}{40},\\
 L_5&\le 1+\frac{F(6/25)}{10}
       +\frac{(53/40)^2F(159/500)}{40},\\
 |d|&\le\frac{159/500}{20[1-(159/500)^2]^2},\\
 \frac1{100}&\le r\le
 \frac{F(3/10)}{100}
       +\frac{(6/25)^2F(159/500)}{400}.
\end{aligned}
\]
These rational bounds lie in the following rectangle:
\begin{equation}
\begin{aligned}
 \gamma&\in[25/36,25/16],\\
 L_5&\in[4449/4000,1428044435067/1190699169842],\\
 d&\in[-1950000/71893441,1950000/71893441],\\
 r&\in[1/100,32204188885/2381398339684].
\end{aligned}
\label{eq:dc-parameter-rectangle}
\end{equation}
The sixteen vertices $\mathcal A_i$ are obtained by choosing
one endpoint of each interval in
\eqref{eq:dc-parameter-rectangle}.
The sensitivity derivative $B=D_XH_0$ is
\[
\begin{aligned}
 B(L_5,d,r)={}&30\varepsilon_6(L_5\varepsilon_5^\top+dc_\beta^\top)\\
            &+30\varepsilon_9((d/10)\varepsilon_5^\top+rc_\beta^\top).
\end{aligned}
\]
Its eight vertices $B_j$ use the endpoint choices for $(L_5,d,r)$.

\subsection{Common quadratic metric}
Choose
\begin{equation}
 P=10^{-8}
 \begin{bmatrix}
 M_{11}&M_{12}&M_{13}\\
 M_{12}^\top&M_{22}&M_{23}\\
 M_{13}^\top&M_{23}^\top&M_{33}
 \end{bmatrix},
 \label{eq:dc-explicit-metric}
\end{equation}
where the blocks correspond to consecutive groups of four
coordinates of $\xi$:
\begingroup
\footnotesize
\setlength{\arraycolsep}{2pt}
\[
M_{11}=
\begin{bmatrix}
16833369448&1574546823&5179541347&1223065555\\
1574546823&11759323492&1392178349&-1132127586\\
5179541347&1392178349&18721179794&2380329450\\
1223065555&-1132127586&2380329450&18215907016
\end{bmatrix}.
\]

\[
M_{12}=
\begin{bmatrix}
-827799300&-16891140&-16145896&-15154332\\
-415771765&33361730&45426804&57636028\\
958235487&-338251507&-325124422&-308548747\\
5405444040&-187994134&-238846900&-306051155
\end{bmatrix}.
\]

\[
M_{13}=
\begin{bmatrix}
-114711753&-114233732&-113756052&34043001662\\
-25702773&-25595546&-25452339&7507122952\\
-119909792&-120791036&-121564946&36883005422\\
-4248619&-6662084&-9109841&3289026138
\end{bmatrix}.
\]

\[
M_{22}=
\begin{bmatrix}
3563394435&-355082336&-485359871&-652529917\\
-355082336&166600375&82627280&96790467\\
-485359871&82627280&207941214&136763398\\
-652529917&96790467&136763398&297070245
\end{bmatrix}.
\]

\[
M_{23}=
\begin{bmatrix}
7818536&6911140&6002981&-654331330\\
1856942&1953344&2087556&-783914695\\
1383295&1478713&1591758&-705568791\\
837577&896952&894162&-600443867
\end{bmatrix}.
\]

\[
M_{33}=
\begin{bmatrix}
101479266&1380635&1380886&-412840019\\
1380635&101482582&1383604&-413748285\\
1380886&1383604&101485996&-414461399\\
-412840019&-413748285&-414461399&124617745438
\end{bmatrix}.
\]
\endgroup
Exact rational $LDL^\top$ factorizations give strictly positive
pivots for $P-I$, $1500I-P$, and for
\[
\begin{aligned}
 -\mathcal A_i^\top P-P\mathcal A_i-P/300&\succ0,
       &&i=1,\ldots,16,\\
 441P-B_j^\top P B_j&\succ0,
       &&j=1,\ldots,8.
\end{aligned}
\]
These tests can be reproduced from
\eqref{eq:core-matrix}, \eqref{eq:dc-parameter-rectangle}, and
\eqref{eq:dc-explicit-metric} using rational arithmetic alone.
The first vertex inequality is affine in $\mathcal A_i$.
The second is equivalent to
$\|P^{1/2}B_jP^{-1/2}\|<21$, which is preserved by convex
combinations. Thus both bounds hold throughout $\mathcal R$.

Once $\mathcal C_R^{A_c}\subset\mathcal R$ is established below,
\eqref{eq:jacobian-mean} carries the first inequality to every
$DF_a(X)$ with $X\in\Omega_R$ and $0\le a\le A_c$.
For the second, write
$\mathcal B(x,u)=B(L_5(x,u),d(x,u),r(x,u))$.
Differentiation of the smoothing integral gives
\[
 D_XH_a(X)=\int_{-1}^1
 \mathcal B(\bar x,\bar\beta+as)\,\mu(\mathrm ds).
\]
Convexity of the induced norm therefore gives the uniform bound
$L_H\le21$. Hence $\alpha=1/600$ is admissible for the full
smoothed family.

\subsection{Ellipsoid and startup bounds}
Set $R^2=3/10$ and $A_c=1/20$.
For any $c\in\mathbb R^{12}$, the support of the ellipsoid is
\begin{equation}
 \max_{\xi^\top P\xi\le R^2}|c^\top \xi|
       =R\sqrt{c^\top P^{-1}c}.
 \label{eq:dc-ellipsoid-support}
\end{equation}
Equation~\eqref{eq:dc-ellipsoid-support} follows by applying Cauchy--Schwarz to
$(P^{-1/2}c)^\top(P^{1/2}\xi)$, with equality in the direction
$P^{-1}c$ when $c\ne0$.
Solving $Py=c$ in rational arithmetic yields
\[
\begin{aligned}
 \tfrac3{10}\varepsilon_4^\top P^{-1}\varepsilon_4
    &<(74151/10^6)^2,\\
 \tfrac3{10}\varepsilon_5^\top P^{-1}\varepsilon_5
    &<(238902/10^6)^2,\\
 \tfrac3{10}c_\beta^\top P^{-1}c_\beta
    &<(247719/10^6)^2.
\end{aligned}
\]
The corresponding support values are approximately
$0.0741504633973$, $0.2389015840121$, and
$0.2477186732812$.
The outward bounds used in the example are therefore
\[
\begin{aligned}
 |\bar v_2-41/40|&<0.074151,\\
 |\bar i_a|&<0.238902,\\
 |\bar\beta-1/40|+A_c&<0.297719.
\end{aligned}
\]
In particular,
$[41/40-0.074151,41/40+0.074151]\subset(4/5,6/5)$,
$0.238902<6/25$, and $0.297719<3/10$.
Thus $\mathcal C_R^{A_c}$ lies strictly inside $\mathcal R$.
Every point of $\mathcal R$ satisfies the cost-domain and duty
constraints, since $v_2\ge4/5$, $|i_a|\le6/25<1$,
$|u-1/40|\le3/10<1$, $|u|\le13/40<1$, and
$|(1+u)i_a|\le159/500<1$.
Compactness of the expanded ellipsoid then gives
$\mathcal C_R^{A_c}\Subset\mathcal D$.

At the target, $\ell(x^\ast,u)=0$ and
\[
 \sigma(x^\ast,u)=\frac{u-u^\ast}{100[1-(u-u^\ast)^2]}.
\]
This function is odd about $u^\ast$. Since $\mu$ is even,
$H_a(X^\ast)=0$ for every $0\le a\le A_c$.
Thus $b=0$ and $X_A=X^\ast$ throughout the admitted amplitude
range.

Under \eqref{eq:initialization}, consider the initial set
$\mathcal K=\{(x_0,\beta_0):\norm{E_0e(0)}_P^2\le1/10\}$.
Then $r_K^2\le1/10$.
For $t_r=1/50$, \eqref{eq:startup-factor} and $L_H\le21$ give
\[
 M_\rho\le
 \exp\!\left[\frac{21}{50}\sqrt\pi
          \left(1-\frac1{2\sqrt2}\right)\right]<\frac53.
\]
For completeness, $\pi<22/7<(9/5)^2$ and
$\sqrt2<10/7$ imply
$\sqrt\pi(1-1/(2\sqrt2))<117/100$.
The exponent is consequently less than $2457/5000<1/2$.
Bounding the exponential series from its cubic term by a
geometric series gives
$e^{1/2}<13/8+(1/48)/(1-1/8)=277/168<5/3$.
It follows that $M_\rho^2r_K^2<5/18<3/10=R^2$.
Together with $b=0$, this proves \eqref{eq:startup-margin} for
every $0<A\le1/20$.

For the initial condition plotted in Fig.~\ref{fig:dc-example},
\[
\begin{aligned}
 E_0e(0)={}&(3/80,1/160,3/80,-1/400,-1/400,\\
           &0,0,0,0,0,0,-1/40)^\top.
\end{aligned}
\]
Substitution into \eqref{eq:dc-explicit-metric} gives the exact value
\[
 \|E_0e(0)\|_P^2
   =\frac{1416192263011}{16000000000000}
   =0.0885120164381875<\frac1{10}.
\]
These calculations verify the regional and startup hypotheses
of \cref{thm:practical-stability}. That theorem yields nominal
practical stabilization for sufficiently large probing frequency.
No numerical value of its sufficient frequency threshold is
obtained from the matrix and support tests above.
\endgroup

\fi

\begin{IEEEbiography}[{\includegraphics[width=1in,height=1.25in,clip,keepaspectratio]{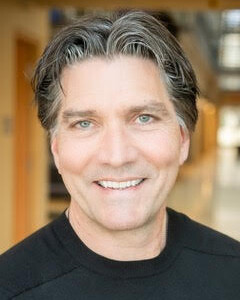}}]{Martin Guay}
(Senior Member, IEEE) received the Ph.D. degree in chemical
engineering from Queen's University, Kingston, ON, Canada, in 1996.

He is a Professor with the Department of Chemical Engineering at
Queen's University. His work concerns nonlinear control and
optimization, with a focus on extremum seeking control, nonlinear
model predictive control, adaptive estimation and control, and
geometric methods.

Dr. Guay is Editor-in-Chief of the \emph{Journal of Process Control}
and a Senior Editor of the \emph{IEEE Transactions on Automatic
Control}. He is a Fellow of the Chemical Institute of Canada.
His honours include the Syncrude Innovation Award, the D.~G. Fisher
Award, the Queen's University Chancellor's Research Award, and
the Premier's Research Excellence Award.
\end{IEEEbiography}

\begin{IEEEbiography}[{\includegraphics[width=1in,height=1.25in,clip,keepaspectratio]{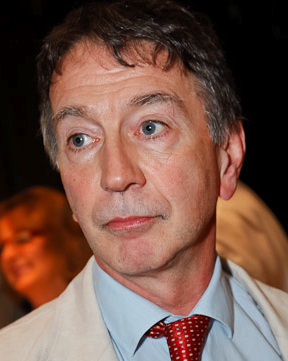}}]{Denis Dochain}
(Fellow, IEEE) received the electrical engineering degree in 1982
and the Ph.D. degree in applied sciences in 1986 from the
Universit\'e catholique de Louvain, Louvain-la-Neuve, Belgium.

He is an Emeritus Full Professor with the ICTEAM Institute,
UCLouvain, and an Honorary Research Director of the Belgian
National Fund for Scientific Research (FNRS). His work addresses
the modelling, estimation, and control of reaction systems, with
applications to biological, chemical, and environmental processes.
His research interests include nonlinear and distributed parameter
systems, state and parameter estimation, adaptive control, and
extremum seeking control.

Prof. Dochain served as Editor-in-Chief of the \emph{Journal of
Process Control} from 2014 to 2020. He is a Fellow of the
International Federation of Automatic Control (IFAC) and received
the IFAC Outstanding Service Award in 2008.
\end{IEEEbiography}

\end{document}